\documentclass[10pt,a4paper]{article}
\usepackage[hmargin=21mm,top=20mm,bottom=20mm]{geometry}
\usepackage[T1]{fontenc}
\usepackage[british]{babel}
\usepackage{lmodern,amsmath,amssymb,amsthm,mathtools,graphicx,booktabs,microtype}
\usepackage{algpseudocode}
\usepackage{placeins,pict2e}

\newcommand{\slotA}{\mathsf{A}}
\newcommand{\slotB}{\mathsf{B}}
\newcommand{\slotC}{\mathsf{C}}
\usepackage[numbers,sort&compress]{natbib}
\usepackage[hidelinks,pdfauthor={Aled Williams},pdftitle={The Mathematics of Secret Santa: Fairness and Repeat Risk in Constrained Gift Exchanges}]{hyperref}
\usepackage{xurl}
\newtheorem{theorem}{Theorem}[section]
\newtheorem{lemma}[theorem]{Lemma}
\newtheorem{proposition}[theorem]{Proposition}
\newtheorem{corollary}[theorem]{Corollary}
\newcommand{\leansigil}{\begingroup\setlength{\unitlength}{1pt}%
  \raisebox{-1.6pt}{\begin{picture}(10,11)
    \linethickness{.55pt}\polygon(5,10.4)(9.3,9)(9.3,5.6)(8.5,3.4)(7,1.8)(5,.5)(3,1.8)(1.5,3.4)(.7,5.6)(.7,9)
    \linethickness{.85pt}\polyline(2.4,5.9)(4.3,4)(7.7,7.6)
  \end{picture}}\endgroup}
\newcommand{\leanmark}{\hyperref[app:lean]{\mbox{\normalfont\footnotesize
  \leansigil}}\enspace\ignorespaces}
\theoremstyle{definition}
\newtheorem{definition}{Definition}[section]
\newtheorem{example}[theorem]{Example}
\theoremstyle{remark}
\newtheorem*{remark}{Remark}
\newcommand{\E}{\mathbb E}
\newcommand{\Prb}{\mathbb P}
\newcommand{\B}{\mathcal B}
\newcommand{\1}{\mathbf 1}
\newcommand{\pos}[1]{\left(#1\right)_+}
\DeclareMathOperator{\per}{per}



\title{The Mathematics of Secret Santa\\[3pt]
\large Fairness and Repeat Risk in Constrained Gift Exchanges}
\author{Aled Williams\\[2pt]
\small Department of Computer Science, Royal Holloway, University of London\\
\small\href{mailto:aled.williams@rhul.ac.uk}{\texttt{aled.williams@rhul.ac.uk}}}
\date{\small 24 December 2026}
\begin{document}
\maketitle
\begin{abstract}
Six friends organise a Secret Santa exchange over two Christmases.
Two procedures give the same distribution over complete assignments
in each year. Under the first, if anyone draws the same name twice,
three friends do so. Under the second, at most one friend repeats.
The probability of any repeat doubles from $1/3$ to $2/3$,
yet the expected number of repeats falls from one to $2/3$.

We minimise the expected number of repeats subject to a bound on
the probability of any repeat. We also impose a common lower bound on
the annual probability of each of the $s$ donor--recipient pairs that
occur in at least one feasible assignment.

For fixed participants and eligibility, with the years interchangeable,
we give an exact linear programme with $3s+1$ variables and show how to
generate a schedule from its solution. For five people over three years,
with only self-gifts excluded, a formulation assigning probabilities to
schedules requires 15,180 variables even after grouping schedules that
differ only in year order. The compact formulation requires 61.

We characterise the annual pair probabilities attainable without repeats.
For a family of exchanges we derive the exact trade-off between repeat
probability and expected count while keeping all annual pair probabilities
fixed. If eligibility varies by year, deciding whether repeats can be
avoided is NP-complete even for two years.
\end{abstract}

\noindent\small\textbf{Keywords}\quad Secret Santa, combinatorial optimisation,
mathematical modelling, bipartite matching, marginal fairness, randomised
assignments, linear programming.\par\normalsize
\section{Introduction}

Suppose we put the names of everyone taking part in a Secret Santa
exchange into a hat. Each person draws one slip and buys a present for the person named on it. What happens if the
last person finds only their own name in the hat? Even if we avoid
this difficulty, we may also want to rule out gifts between members
of the same household.

We could list all the assignments that satisfy the restrictions and
choose one uniformly at random. Does each participant then have an
equal chance of drawing each of their possible recipients?

If we plan to repeat the exchange next Christmas, should we draw
independently each year or coordinate the two draws? The answer
depends on what we mean by avoiding repeats.

\subsection*{A gift exchange over two Christmases}

Suppose that Alice, Ben and Cara are to give presents to Dan, Eve and
Fran. Alice can give to Dan or Eve, Ben can give to Dan or Fran, and
Cara can give to any of the three.

Notice that specifying whom Cara draws determines both Alice's and
Ben's recipients. For example, if Cara gives to
Dan, Alice must give to Eve and Ben must give to Fran. This gives
column~$\slotC$ of Table~\ref{tab:names}.

\begin{table}[htbp]\centering
\caption{The three possible assignments from the first group to the second.
Each entry gives the recipient of the donor's gift.}\label{tab:names}
\begin{tabular}{@{}lccc@{}}\toprule
Donor & Assignment $\slotA$ & Assignment $\slotB$ & Assignment $\slotC$\\\midrule
Alice & Dan & Eve & Eve \\
Ben & Fran & Dan & Fran \\
Cara & Eve & Fran & Dan \\
 
\bottomrule\end{tabular}
\end{table}

We arrange the return gifts so that Dan, Eve and Fran never repeat.
In that order they give to Ben, Cara and Alice one year and to Cara,
Alice and Ben the other. We allow just these six pairs. We choose
the order of the two return assignments uniformly at random,
independently of the first group's draws. Consequently, we need only
look at Table~\ref{tab:names} to count repeats.

The probability that a particular donor draws a particular name is the
\emph{marginal probability} of that pair. To give Cara equal chances,
each column must have probability $1/3$ in each year, since her three
recipients occur in different columns. We still have to decide how the
two choices are related.

\begin{table}[htbp]\centering\small
\caption{Two procedures for choosing the first group's assignments.
Within each procedure all the listed plans are equally likely.
A repeat occurs when a donor gives to the same recipient in both years.}
\label{tab:choices}
\begin{tabular}{@{}ccc@{\qquad\qquad}ccc@{}}\toprule
\multicolumn{3}{c}{First procedure ($1/3$ per plan)} & \multicolumn{3}{c}{Second procedure ($1/6$ per plan)}\\
\cmidrule(r){1-3}\cmidrule(l){4-6}
Year 1 & Year 2 & Repeats & Year 1 & Year 2 & Repeats\\\midrule
$\slotA$ & $\slotB$ & 0 & $\slotA$ & $\slotB$ & 0\\
$\slotB$ & $\slotA$ & 0 & $\slotB$ & $\slotA$ & 0\\
$\slotC$ & $\slotC$ & 3 & $\slotA$ & $\slotC$ & 1\\
 & &  & $\slotC$ & $\slotA$ & 1\\
 & &  & $\slotB$ & $\slotC$ & 1\\
 & &  & $\slotC$ & $\slotB$ & 1\\
\bottomrule\end{tabular}

\end{table}

For the first procedure in Table~\ref{tab:choices}, choose
$\slotA\slotB$, $\slotB\slotA$ or $\slotC\slotC$ with probability
$1/3$ each, where $\slotA\slotB$ means $\slotA$ followed by $\slotB$.
Since $\slotA$ and $\slotB$ have no pair in common, the only way a
repeat can occur is if we choose $\slotC$ twice. In this case all
three donors repeat. Hence the probability of any repeat is $1/3$
and the expected number of repeats is $0(2/3)+3(1/3)=1$.

For the second procedure we choose two different columns in order,
each of the six possibilities being equally likely. Observe that
$\slotC$ shares Ben's recipient with $\slotA$ and Alice's recipient
with $\slotB$. It follows that four of the six plans give rise to
exactly one repeat. Both the probability of any repeat and the expected
number of repeats are therefore $2/3$.

\begin{table}[htbp]\centering\small
\caption{Outcomes over two Christmases. At an annual probability floor
of $1/3$ for every possible pair, the first procedure minimises the
probability of any repeat and the second minimises the expected count
(Theorem~\ref{thm:family}).}
\label{tab:six}
\begin{tabular}{@{}lcc@{}}\toprule
Outcome & First procedure & Second procedure\\\midrule
Probability of any repeat & $1/3$ & $2/3$ \\
Expected number of repeats & $1$ & $2/3$ \\
Probability that Cara repeats & $1/3$ & $0$ \\
Mean repeats given at least one & $3$ & $1$ \\
Annual marginal floor & $1/3$ & $1/3$ \\
 
\bottomrule\end{tabular}
\end{table}

In either year each column of Table~\ref{tab:names} has probability
$1/3$. We choose the return assignment independently, giving each of
the two possibilities an equal chance. Hence each of the six complete
assignments has probability $1/6$ in that year under either procedure.

What changes for Cara? Under the first procedure Alice, Ben and Cara
repeat together, with probability $1/3$. Under the second, Cara
never repeats. Alice and Ben still repeat with probability $1/3$ each,
but never together. The chance of a repeat somewhere in the group has
doubled, yet no individual faces a higher chance.

Can either procedure be improved? In each year we require every possible
pair to have probability at least $1/3$. This is the largest guarantee
we can give, since Cara has three possible recipients. It also forces
the three columns to be equally likely. Under this condition the first
procedure minimises the probability of any repeat and the second
minimises the expected number of repeats.

Let $D$ count the years in which we choose $\slotC$, and let $R$ count
repeats. Since $\slotC$ has probability $1/3$ each year, $\E D=2/3$.
Since $\slotC$ shares a pair with every possible choice for the other
year, $D>0$ implies that there is a repeat. Also $D\le2$.
Thus $2/3=\E D\le 2\Prb(R>0)$, giving the lower bound $1/3$ attained
by the first procedure.

For the second bound, consider just Alice giving to Eve and Ben giving
to Fran. Each of $\slotA$ and $\slotB$ uses one of these pairs and
$\slotC$ uses both. Over two years there are $2+D$ gifts along these
two pairs. At most two are first uses, so $R\ge D$ and $\E R\ge 2/3$.
The second procedure attains this bound.

\subsection*{The modelling problem}

How could we find the procedures in Table~\ref{tab:choices} without guessing?
Keeping the return gifts as before, we could assign a probability
variable to each of the nine ordered pairs of columns in Table~\ref{tab:names}.

With $m$ feasible assignments and $T$ years there are $m^T$ ordered
schedules. For five people over three Christmases, with only self-gifts
excluded, we still need $15\,180$ variables after grouping schedules
that differ only in the order of the years.

Do we need to know the probability of every schedule in order to draw
one? Imagine tossing a coin just once for the whole period. On one
outcome we insist on a repeat-free schedule. On the other we allow
repeats. The linear programme chooses the bias of the coin and the
contribution of each outcome to each pair's annual probability. We
can then generate a schedule whichever way the coin falls.

With the same participants and eligibility each year, and a prescribed
annual probability floor, this formulation has $3|S|+1$ variables,
where $S$ consists of the pairs that occur in at least one feasible
assignment. For the five participants this gives 61 variables.
Theorem~\ref{thm:risk} shows that the two formulations have the same
optimum. Theorem~\ref{thm:family} gives the exact trade-off between
repeat probability and expected count for a family extending our
six-person exchange. Every annual pair probability can stay fixed
along this trade-off.

Sections~3 and~4 establish which probabilities we can offer in one
year. Section~5 asks which of these we can retain without repeats
(Proposition~\ref{prop:cut}).
Section~6 minimises the expected count under a bound on repeat risk. In
Section~7 we examine what changes when the years cease to be
interchangeable or reciprocal gifts are prohibited. Sections~8 and~9
compare ways of generating assignments and report computational
experiments.

\noindent\hyperref[app:lean]{\leansigil}\quad\textbf{Reading the proofs.}
A shield links to Appendix~\ref{app:lean},
where Table~\ref{tab:proofs} identifies the corresponding Lean declaration.

\section{Related work}

\paragraph{Constrained assignments and Secret Santa.}
The way in which the names are drawn is itself of interest. For
example, Crane and Dye \cite{crane} compare simultaneous and sequential
draws, taking into account the incentive to receive a present from a
particularly generous participant. Steinicke et al.\ \cite{penz} count
reciprocal exchanges among derangements. Liberti and Raimondi
\cite{liberti} model exclusions using directed cycle covers and consider
what a participant can infer about the other assignments. Mauw et al.\
\cite{mauw} consider secure protocols. Throughout this paper we assume
that the organiser is trusted to carry out the specified procedure.
Notice, for instance, that if Cara knows her recipient in
Table~\ref{tab:names}, she also knows whom Alice and Ben have drawn.

\paragraph{Randomisation and fairness.}
Sports draws provide another reason to examine the distribution produced
by a constrained procedure \cite{csato}. A uniform feasible assignment
is a useful sampling benchmark, while ordinal efficiency and envy-freeness
depend on participants' preferences \cite{ps}. Hojny et al.\ \cite{hojny}
relate equal and max--min inclusion probabilities to fractional partitioning
and covering. Our single-year objective is their max--min criterion applied
to pairs. Specifying marginals leaves a further choice of distribution.
Entropy maximisation under such constraints is studied by Singh and
Vishnoi \cite{singh} and, for panel selection, by de Azevedo and
G\"olz \cite{sortition}.

\paragraph{Repeated matching.}
Caragiannis and Narang \cite{repeated} consider fairness and efficiency
over repeated allocations. Lim et al.\ \cite{maximin} investigate the least
advantaged agent's utility at the end of the horizon or at intermediate
stages. In our setting, fairness concerns the probabilities of individual donor--recipient pairs. When a pair may occur twice, its expected frequency alone need not
determine its probability of occurring at least once. The example in
Section~1 shows why we must also consider which donors experience
repeats together.

There is also a deterministic version of the planning problem. In the
$p$-layer planar three-dimensional assignment problem, sometimes called
the repeated assignment problem, we choose $p$ pairwise disjoint
permutations with a cost for each pair in each layer \cite{custic}.
Taking a layer to be a year and assigning cost one to prohibited pairs
and zero to the rest gives the feasibility question of Section~7.3
by asking for total cost zero. A solution specifies who gives to
whom in every year. Here we choose the probabilities with which
different schedules are used.

\paragraph{Mathematical programming.}
The Birkhoff--von Neumann theorem lets us implement a matrix of
probabilities by choosing among complete assignments
\cite{birk,von,budish,bal}. Lin and Zhang \cite{frac} give the
bipartite factor threshold underlying our zero-floor case. We use a special
case of dependent rounding \cite{round} to turn expected numbers of gifts into integer counts
while preserving their expectations and keeping the row and column sums fixed. The weighted marginal matrices in Section~6 follow the principle of
representing convex combinations by separate weighted copies of polyhedra
in disjunctive programming \cite{balas}. 
Combining these ideas lets us ask how small the expected number of
repeats can be when we guarantee each supported pair a minimum annual
probability and bound the chance of any repeat. We can implement
the resulting probabilities without first listing the possible schedules.

\section{The assignment formulation}

We first consider a single year. Let $V=\{1,\ldots,n\}$ be the set of
participants, where $n\ge2$. For each ordered pair $i,j\in V$ we introduce
the binary decision variable
\[
 x_{ij}=\begin{cases}
 1 &\text{if participant $i$ gives a gift to participant $j$,}\\
 0 &\text{otherwise.}
 \end{cases}
\]
Notice that we have introduced a variable for each \emph{ordered} pair.
For example, specifying that Alice gives to Dan places no direct
restriction on whom Dan draws.

Each donor gives one present, so each row of $X=(x_{ij})$ must sum to one.
Thus
\[
 \sum_{j\in V}x_{ij}=1\qquad\text{for every } i\in V.
\]
These equations alone would allow several participants to draw the
same name. To ensure that each participant also receives exactly one
gift, we fix the recipient $j$ and require
\[
 \sum_{i\in V}x_{ij}=1\qquad\text{for every } j\in V.
\]

\subsection{Eligibility constraints and feasibility}

Suppose now that the organiser provides us with a list of the names
each participant may draw. We can represent this information by the
eligibility matrix $A$, where
\[
 A_{ij}=\begin{cases}
 1 &\text{if $i$ is permitted to give to $j$,}\\
 0 &\text{otherwise.}
 \end{cases}
\]
The entries of $A$ are given data, whereas the entries of $X$
are to be determined. The restriction
\[
                 x_{ij}\le A_{ij}\qquad\text{for every }i,j\in V
\]
fixes $x_{ij}$ to zero whenever the pair is excluded. We set $A_{ii}=0$
for every $i$. To exclude gifts within households we also set $A_{ij}=0$
whenever $i$ and $j$ belong to the same household.

Writing $\1$ for the column vector of ones, the complete formulation is
\begin{equation}\label{eq:assignment}
 X\1=\1,\qquad X^\top\1=\1,\qquad
 x_{ij}\in\{0,1\},\quad x_{ij}\le A_{ij}\quad(i,j\in V).
\end{equation}
There are $n^2$ binary variables and $2n$ assignment equations before
exclusions. At this stage we require only a feasible solution
to~\eqref{eq:assignment}.

Since every row and column of $X$ contains exactly one non-zero entry,
each solution defines a permutation $\sigma$ of $V$, with $\sigma(i)=j$
when $x_{ij}=1$. The diagonal exclusions make $\sigma$ a derangement,
that is, a permutation without fixed points. If $G$ is the directed graph
with an arc $i\to j$ whenever $A_{ij}=1$, the selected arcs form disjoint
directed cycles covering all participants. We write $\Omega(G)$ for
the set of feasible assignments, identifying each assignment with its
permutation or its matrix as convenient.

\begin{figure}[htbp]\centering
\includegraphics[width=.76\linewidth]{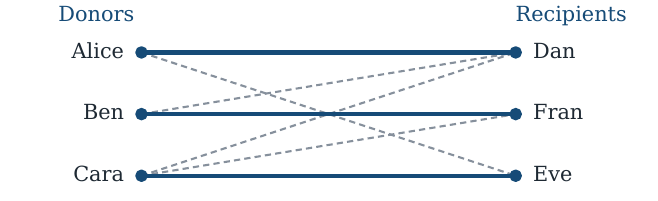}
\caption{The first group's gifts in Table~\ref{tab:names}. Solid lines
give assignment $\slotA$ and dashed lines show the remaining eligible
pairs. The recipients have been ordered to align the selected pairs.}
\label{fig:assignment}
\end{figure}

Each person has two roles. We put one copy of each person in a set $L$
of donors and another in a set $\mathcal R$ of recipients. Join donor $i$
to recipient $j$ if $A_{ij}=1$. This graph is \emph{bipartite} since
each edge joins the two sets. A \emph{perfect matching} selects
exactly one edge at every vertex.

These are precisely our row and column constraints. Figure~\ref{fig:assignment}
shows one direction of the introductory exchange. In the other direction
Dan, Eve and Fran appear as donors and Alice, Ben and Cara as recipients.

A necessary condition for an assignment to exist is that any $h$ donors
have at least $h$ possible recipients between them. Writing $N(I)$
for the set of neighbours of $I\subseteq L$, this amounts to requiring
$|N(I)|\ge |I|$ for every $I\subseteq L$. Hall's theorem \cite{hall}
tells us that this condition is also sufficient.

For example, if the only exclusions are within households, no household
can contain more than $n/2$ participants, since its members must give
all their presents to people outside the household. To see that this
suffices, observe that a set of donors from one household has the
entire complement as neighbours, while a set meeting two or more
households has all $n$ recipients as neighbours.

We can decide feasibility in polynomial time by finding a maximum
bipartite matching \cite{hk}. If we also wish to optimise a linear
score we obtain the classical assignment problem \cite{kuhn}, which
can be solved by linear programming (Lemma~\ref{lem:birk}).

Whenever we consider a probability distribution over assignments,
we assume that at least one feasible assignment exists, i.e.\ $\Omega(G)\ne\varnothing$. Even then,
can every name on a donor's list actually be drawn? Choosing it might
leave another donor with no one to give to.

\begin{definition}[Eligible and supported edges]
A pair is \emph{eligible} if $A_{ij}=1$. It is \emph{supported} if at
least one feasible assignment uses it. Write $S$ for the set of supported
edges and $s_{ij}=\1_{\{(i,j)\in S\}}$ for its incidence entries.
\end{definition}
\begin{example}[A name that can never be drawn]
If the only allowed arcs are
$1\to2\to3\to1$ and $1\to3$, the last arc is locally eligible but can
never occur, since donor 2 has no alternative to recipient 3.
Requiring every eligible pair to have positive probability would therefore
rule out this exchange, even though it has a feasible assignment.
\end{example}

We can find all supported pairs from a single perfect matching $\sigma$.
Draw an arc $i\to k$ on the donors if $i$ could give to the person
currently assigned to $k$, that is, if $A_{i,\sigma(k)}=1$. For example,
if $i$ and $k$ can each take the other's recipient, they can exchange
recipients without leaving anyone out. On a longer directed cycle,
each donor takes the next donor's recipient. Each recipient on the
cycle still receives exactly one gift.
Conversely, any new matching permutes the original recipients and so
consists of such cycles. Thus an \emph{eligible} pair $(i,\sigma(k))$ is supported exactly when
$i$ and $k$ can reach one another along directed paths, or equivalently
belong to the same strongly connected component.

\section{Randomisation and marginal fairness}\label{sec:fair}

\subsection{Uniform assignments and uniform marginal probabilities}

Alice can draw one of two names. If we choose a column of
Table~\ref{tab:names} uniformly, she draws Dan with probability $1/3$
and Eve with probability $2/3$. The reason is that the choice of Dan
leaves only one way of assigning Ben and Cara, whereas the choice of
Eve leaves two. Each column admits the same two assignments in the
opposite direction, so choosing uniformly from all six complete
assignments gives the same probabilities.

Let $\pi$ describe the probabilities with which we choose the assignments
in $\Omega(G)$. We now regard $X$ as a random matrix and define the
\emph{marginal probability} of a pair by
\[
 p_{ij}=\Prb_\pi(X_{ij}=1)=\E_\pi X_{ij}.
\]
The last equality follows since $X_{ij}$ is binary. Consequently
$P=(p_{ij})=\E_\pi X$. Taking expectations in~\eqref{eq:assignment} gives
\[
 \sum_{j\in V}p_{ij}=1\quad(i\in V),\qquad
 \sum_{i\in V}p_{ij}=1\quad(j\in V).
\]
A nonnegative matrix with these row and column sums is called
\emph{doubly stochastic}. Moreover, $p_{ij}=0$ outside $S$.

We can now ask two questions. If we choose an assignment uniformly,
what probabilities do we give Alice? Conversely, if we specify the
probabilities we would like her and the other donors to have, can
we organise such a draw?

\paragraph{Counting uniform assignments.}
For a uniform assignment we can compute $p_{ij}$ by counting completions,
as we did for Alice. For an $n\times n$ matrix $A$, its \emph{permanent}
is the sum over all permutations $\sigma$ of $V$ given by
\[
                   \per A=\sum_\sigma\prod_{i\in V}A_{i,\sigma(i)}.
\]
The products are those in the determinant, all taken with a positive
sign. For binary $A$ a product is one precisely when the corresponding
assignment is feasible.

Once we assign $i$ to $j$, we can delete row $i$ and column $j$.
The permanent of the remaining matrix $A_{-i,-j}$ counts the ways
to complete this assignment. Hence for the uniform distribution $U$,
\begin{equation}\label{eq:permanent}
 |\Omega(G)|=\per A,\qquad P^U_{ij}=A_{ij}\frac{\per A_{-i,-j}}{\per A}.
\end{equation}
If only self-gifts are excluded, $\per A$ is the number $D_n$ of
derangements of $n$ participants. For example, $D_5=44$.
Appendix~\ref{app:cycles} derives the formula for $D_n$ and considers
the additional restriction of excluding reciprocal gifts.

For a small exchange we can list all the assignments. As $n$ increases,
the distinction between finding one and counting them all becomes
important. A matching algorithm determines in polynomial time whether
$\per A$ is positive. Computing its value, even for a binary matrix,
is $\#\mathrm P$-complete \cite{valiant}. Here $\#\mathrm P$ concerns
the number of solutions verifiable in polynomial time, in our case
the number of permutations satisfying the exclusions.

One might ask whether the restriction $A_{ii}=0$ makes the counting
problem any easier. For any binary square
matrix $B$, the matrix $\left(\begin{smallmatrix}0&B\\I&0\end{smallmatrix}\right)$
has zero diagonal and permanent $\per B$, since its lower rows are
forced. Thus the same hardness result applies. There is, however, a
fully polynomial randomised approximation scheme for the permanent
\cite{jsv}. We return to the question of sampling in
Section~\ref{sec:methods}.

\paragraph{Prescribing the probabilities.}
We now return to the second question. We have seen that a proposed
matrix $P$ must be doubly stochastic and vanish outside $S$. The
Birkhoff--von Neumann theorem shows that these conditions suffice.
We index pairs by $e=(i,j)$ and write $p_e=p_{ij}$.

\begin{lemma}[Classical decomposition {\cite{birk,von}}]\label{lem:birk}
\leanmark The set of attainable marginal matrices is
$\B(S)=\{P\ge0:P\1=P^\top\1=\1,\ p_e=0\ (e\notin S)\}$.
\end{lemma}
\begin{proof}
Necessity follows by taking expectations. Conversely, consider any $r$
rows of $P\in\B(S)$. Their entries sum to $r$. Since each column sums
to one, these rows must have positive entries in at least $r$ columns.
Hall's theorem therefore gives a perfect matching using positive entries.

Let $X^{(1)}$ be its matrix and $\lambda_1$ the smallest entry of $P$
selected by this matching. Subtracting $\lambda_1 X^{(1)}$ leaves a
nonnegative matrix with every row and column sum equal to $1-\lambda_1$.
If this sum is positive, we can divide by it to apply Hall's theorem
again. Each time, we subtract the smallest selected entry of the
\emph{unscaled} remainder times the matching matrix. At least one
positive entry disappears at each step, so after $m'$ steps we have
\[
 P=\sum_{\ell=1}^{m'}\lambda_\ell X^{(\ell)},\qquad
 \sum_{\ell=1}^{m'}\lambda_\ell=1.
\]
Choosing $X^{(\ell)}$ with probability $\lambda_\ell$ now gives marginal matrix $P$.
\end{proof}

In particular, once we have specified the probability with which each
donor draws each of their possible recipients, it remains only to check
that the probabilities in each column sum to one. We can use this
observation to compare two natural interpretations of a fair draw.

The \emph{degree} of a vertex is the number of supported edges meeting
it. Write $d_i$ for the degree of donor $i$ and $c_j$ for that of
recipient $j$. A graph in which every vertex has degree $d$ is
\emph{$d$-regular}. We can now distinguish two targets,
\[
  D_{ij}=\frac{s_{ij}}{d_i}\quad\text{(donor uniformity)},\qquad
  C_{ij}=\frac{s_{ij}}{c_j}\quad\text{(recipient uniformity)}.
\]
Suppose firstly that we wish to give each donor an equal chance of
drawing any of their possible recipients. By Lemma~\ref{lem:birk} this
is possible if and only if $\sum_{i:s_{ij}=1}1/d_i=1$ for each $j$.
Interchanging the roles of the donors and recipients gives the
corresponding condition for $C$.

For both requirements to hold we must have $d_i=c_j$ whenever
$(i,j)\in S$. Following a path in the bipartite graph, we see that
this is equivalent to each connected component being regular. The
degrees of distinct components may differ. If we require the same
probability on \emph{all} supported pairs, these degrees must also
coincide.

\begin{example}[When equal chances are impossible]\label{ex:irreg}
Consider four participants. Participant 1 can give to 2 or 3,
and participant 2 can give to 1, 3 or 4. In donor order the four
sets of possible recipients are
\[
       \{2,3\},\qquad \{1,3,4\},\qquad \{2,4\},\qquad \{1,3\}.
\]
Listing the recipients in the same order gives three assignments,
$2143$, $2341$ and $3421$. For instance, $2143$ means that donors
1, 2, 3 and 4 draw 2, 1, 4 and 3, respectively. All eligible pairs occur. If we choose
uniformly among the three assignments, participant 1 draws participant 2
with probability $2/3$. Could we give each donor equal chances among
their own recipients? Only donors 2 and 4 can give to participant 1.
Their contributions would sum to $1/3+1/2=5/6$, leaving the first
column short of the required total of one.
\end{example}

Suppose we can relabel donors and recipients, preserving eligibility,
so as to send one edge to another. Relabelling gives a bijection between
the assignments containing these edges. Hence $P^U$ is constant on
each orbit of edges under these symmetries. For unrestricted derangements
any two edges are related by relabelling the participants. The next
example shows why equal degrees alone do not suffice.

\begin{example}[Five-person ring]\label{ex:ring}
Seat five participants in a circle. Each can give to someone one, two
or three places ahead. We can give all three choices equal probability
by choosing one of the three offsets uniformly and asking everyone to
use it. What happens if we choose uniformly from all thirteen feasible
assignments instead?

Let $s(X)$ count the donors who give to the person two places ahead
in assignment $X$. Give $X$ weight $z^{s(X)}$. When we add these
weights, the coefficient of $z^s$ counts the assignments in which
exactly $s$ donors make this choice. Grouping the thirteen assignments
by $s$ gives
\begin{center}
\begin{tabular}{@{}lrrrrrr@{}}\toprule
Donors choosing offset two, $s$ & 0 & 1 & 2 & 3 & 4 & 5\\
\midrule
Assignments & 2 & 5 & 0 & 5 & 0 & 1 \\
 
\bottomrule\end{tabular}
\end{center}
Reading the second row as coefficients gives the generating polynomial
\[
 Z(z)=2+5z+5z^3+z^5.
\]
To see why, number the seats modulo five and relabel each recipient
$j$ as $j-2$ modulo five. A gift now corresponds to a loop or a step
to a neighbouring seat. A cycle of length at least three must go round
the pentagon in one of two directions. Otherwise we have zero, one or
two disjoint adjacent transpositions, giving one, five or five choices
respectively. For example, the term $5z^3$ counts the five assignments
in which exactly three donors give to the person two places ahead.

Observe that $Z'(1)$ counts the total number of times the middle
choice occurs in the thirteen assignments. By rotational symmetry
each donor makes this choice equally often. Hence under $U$ its
probability is $Z'(1)/(5Z(1))=5/13$. In the relabelled pentagon, reflection in the
axis through the donor interchanges the two neighbouring steps and
fixes the loop. The other two offsets therefore have probability
$4/13$ each.
\end{example}

\begin{figure}[tb]
\centering
\includegraphics[width=.92\linewidth]{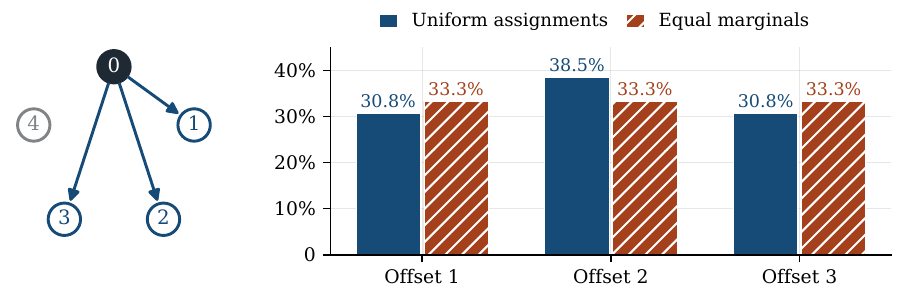}
\caption{Five friends round the table. Arrows show the three choices for
one donor. Rotating the seats gives the same alternatives for every donor.
Uniform selection among the thirteen assignments favours the recipient two places ahead.}
\label{fig:ring}
\end{figure}

\subsection{Maximising the marginal probability floor}

In Example~\ref{ex:irreg} we cannot give every donor equal probabilities
over their own possible recipients. We can, however, ask for the largest
probability that we can guarantee to \emph{every} supported pair.

\begin{definition}[Marginal probability floor]
The floor of $P$ is $\min_{e\in S}p_e$. Its largest single-year value is
$f_1=\max_{P\in\B(S)}\min_{e\in S}p_e$.
\end{definition}
Introducing a variable $f$ gives the linear programme
\[
       \max f\qquad\text{subject to}\qquad P\in\B(S),\quad
       p_{ij}\ge f\quad ((i,j)\in S).
\]
Several marginal matrices may attain $f_1$. To distinguish them, a
lexicographic rule would next maximise the second smallest probability,
and so on.

To see that $f_1$ is always positive, choose for each supported pair an
assignment containing it. Selecting uniformly from this list of $|S|$
assignments, retaining any repetitions, gives $f_1\ge 1/|S|$. On the
other hand, summing the probabilities at a vertex of maximum degree
$\Delta(S)$ gives $\Delta(S)f_1\le1$.

For a $d$-regular bipartite graph we attain this upper bound by setting
$p_{ij}=1/d$ on every supported pair. Since the $d$ entries in each
row must sum to one, $[s_{ij}/d]$ is the unique optimal marginal
matrix. As we shall see, the distribution over assignments need not be unique.

\begin{table}[htbp]\centering\small
\caption{Distinct criteria for a single random assignment. The first
and last concern complete assignments. The other three concern pairs.}
\label{tab:criteria}
\begin{tabular}{@{}lp{.61\linewidth}@{}}\toprule
Criterion & Quantity held equal or optimised\\\midrule
Uniform assignment & Each complete feasible assignment has probability $1/|\Omega|$.\\
Donor uniformity & Each supported recipient of donor $i$ has probability $1/d_i$.\\
Recipient uniformity & Each supported donor of recipient $j$ has probability $1/c_j$.\\
Max--min fairness & The smallest supported pair probability is maximised.\\
Maximum entropy & Uncertainty of the complete assignment is maximised subject to the chosen constraints.\\\bottomrule
\end{tabular}
\end{table}

\paragraph{Absolute and relative probability floors.}
A floor of $1/10$ gives a donor with ten possible recipients exactly
the same chance of drawing each one. For a donor with two possible
recipients it permits probabilities as different as $1/10$ and $9/10$.
We can instead compare the probability of each pair with the donor's
equal share $D_{ij}=1/d_i$. Maximising the smallest fraction of this
share gives the relative floor
\[
 \alpha^*=\max_{P\in\B(S)}\min_{(i,j)\in S}\frac{p_{ij}}{D_{ij}}
 =\max_{P\in\B(S)}\min_{(i,j)\in S}d_i p_{ij}.
\]
This too is a linear programme, with constraints $d_ip_{ij}\ge\alpha$.

We can also minimise absolute or squared deviations from a target.
If a target row sums to one and assigns mass $a_i$ to unsupported
pairs, the sum of absolute deviations in that row is at least $2a_i$.
Removing this mass accounts for $a_i$ and reallocating it accounts for
at least as much again. Given comparable preference scores $u_e$, we can
maximise $\sum_e u_ep_e$ while enforcing $p_e\ge f$.

\paragraph{Maximum entropy.}
On the ring, a common random offset gives each supported pair
probability $1/3$ but uses only three of the thirteen assignments
(Figure~\ref{fig:ring}). Can we give all thirteen positive probability
while retaining this floor?

To compare distributions over complete assignments we use
Shannon entropy
$H(\pi)=-\sum_X\pi_X\log\pi_X$, with $0\log0=0$ and natural logarithms
\cite{shannon}. The uniform distribution maximises entropy without
marginal restrictions. On the ring the maximum entropy at the
optimal floor is approximately $2.5486$ nats, compared with
$\log 3$ for the three shifts and $\log 13\simeq2.5649$ for the
unrestricted optimum. Appendix~\ref{app:entropy} derives the maximising
distribution, which gives positive probability to all thirteen assignments.
Whether we use the three shifts or the maximum-entropy draw at this
floor, each supported pair has probability $1/3$. Hence summing
the entropies of the individual donors' choices would fail to distinguish
between them (Table~\ref{tab:criteria}).

\section{Coordinating assignments over multiple years}\label{sec:repeat}

A table of annual probabilities tells us how likely Alice is to draw
Eve this Christmas. To determine the probability that she draws Eve
twice, we also need to know how the second year's choice depends on the
first. We therefore take a complete schedule as our random outcome.

Let $T$ be a positive integer and assume that the participants and
eligibility matrix remain fixed. Write $X^t$ for the assignment matrix
in year $t$, so a schedule consists of $(X^1,\ldots,X^T)$. For a real
number $x$, let $x_+=\max\{x,0\}$.
\begin{definition}[Repeat count and repeat probability]
Define the integer counts $N=\sum_t X^t$, the annual
average $P=\E N/T$ and the number of excess uses
\begin{equation}\label{eq:excess}
 R(N)=\sum_{e\in S}\pos{N_e-1}
     =nT-|\{e:N_e>0\}|.
\end{equation}
The \emph{repeat probability} is $\Prb(R(N)>0)$.
\end{definition}
For example, if Alice draws Eve, Dan and Eve, in that order, we count
one repeat, even though the gifts to Eve are in non-consecutive years.
If she draws Eve on all three occasions, we count two. By the second
expression in~\eqref{eq:excess}, minimising $R$ is equivalent to maximising
the total number of distinct recipients summed over all donors. This
need not maximise the smallest number of distinct recipients of any
one donor.

Notice that we are free to permute the years without altering $N$.
In particular, if we order them uniformly at random, each of the $T$
assignments is equally likely to occur in any given year. Hence the
marginal matrix in \emph{each} year is $P$. In particular, $p_e$ is the
probability of pair $e$ in any given year, whereas $Tp_e$ is the expected
number of gifts along this pair over all $T$ years. Every use after the
first adds one to $R$. These probabilities are unconditional, before
we know whom anybody has drawn in an earlier year.

\subsection{Independent and coordinated assignments}
Suppose we organise a fresh exchange each December using the same
probability distribution, independently of all previous exchanges. For a single edge
$N_e\sim\mathrm{Binomial}(T,p_e)$. Since
$(N_e-1)_+=N_e-\1_{\{N_e>0\}}$, its expected contribution is
$Tp_e-1+(1-p_e)^T$. Summing gives
\begin{equation}\label{eq:ind}
  \E R_{\mathrm{ind}}=nT-\sum_{e\in S}\big[1-(1-p_e)^T\big].
\end{equation}
This calculation uses independence between years for each pair.
It requires no independence between donors.

For comparison with Section~1, only the first group now draws
independently from year to year. We choose a column of
Table~\ref{tab:names} uniformly each year, keeping the return gifts
repeat-free as before. The
entry in row $i$ and column $j$ below gives the number of repeats
when we choose assignment $i$ followed by assignment $j$.
\[
\begin{array}{c|ccc}
 \text{Year 1}\backslash\text{Year 2}&\slotA&\slotB&\slotC\\\hline
 \slotA & 3 & 0 & 1 \\
\slotB & 0 & 3 & 1 \\
\slotC & 1 & 1 & 3 \\
 
\end{array}
\]
Of the nine equally likely outcomes, two give no repeats, four give
one repeat and three give three repeats. Thus the probability of any
repeat is $7/9$ and the expected number is $(3\cdot3+4\cdot1)/9=13/9$.
Observe that either procedure in Table~\ref{tab:six}
improves on both figures, although in each of the three procedures the
probability of selecting any given column in either year is $1/3$.

\subsection{Constructing schedules from marginal probabilities}

Suppose that we wish to implement a given annual marginal matrix $P$.
A first attempt might be to multiply $P$ by $T$ and assign each pair
$e$ to $Tp_e$ of the $T$ years. However,
$Tp_e$ need not be an integer. We therefore consider how to round the
entries of $TP$ while retaining their expected values.

For example, suppose two donors are to give to two other participants
over two years. Consider the following matrix of expected counts,
together with two possible integer matrices,
\[
 M=\begin{pmatrix}1.4&0.6\\0.6&1.4\end{pmatrix},\qquad
 M_+=\begin{pmatrix}2&0\\0&2\end{pmatrix},\qquad
 M_-=\begin{pmatrix}1&1\\1&1\end{pmatrix}.
\]
The two row labels and the two column labels refer to different people,
so the diagonal entries here are permitted. Rounding the four entries
independently could leave a donor giving three gifts in two years.
Instead, if we increase the first entry by $0.6$, we must decrease
the two off-diagonal entries by $0.6$ and increase the remaining entry by
$0.6$. This gives $M_+$. Moving in the opposite direction by $0.4$
gives $M_-$. In $M_+$ the two donors each draw the same name twice,
whereas in $M_-$ they interchange recipients in the second year.

Both choices preserve every row and column sum. To preserve the expected
counts as well, choose the first matrix with probability $0.4$ and the
second with probability $0.6$, since
\[
                     0.4 M_+ + 0.6 M_- = M.
\]
The four entries form a cycle in the bipartite graph. The following
construction applies the same alternating changes to longer cycles.

\begin{lemma}[Balanced implementation]\label{lem:round}
\leanmark For every $P\in\B(S)$ there exists a distribution on schedules with $\E X^t=P$ for each $t$
such that, simultaneously for every edge,
$N_e\in\{\lfloor Tp_e\rfloor,\lceil Tp_e\rceil\}$ almost surely.
\end{lemma}
\begin{proof}
Consider the bipartite graph corresponding to the fractional entries of
$M=TP$. Since each row and column sum is an integer, no row or column
can contain precisely one fractional entry. Hence, if the graph has an
edge, it contains a cycle, which is necessarily even. Assign alternating
signs to its edges and let $\Gamma$ be the corresponding matrix, with
zeros elsewhere. Let $\eta_+,\eta_->0$
be the largest distances we can move along $\Gamma$ and $-\Gamma$ while remaining
between the original floors and ceilings. Replace $M$ by $M+\eta_+\Gamma$ with
probability $\eta_-/(\eta_++\eta_-)$ and by $M-\eta_-\Gamma$ otherwise.
Each move preserves all row and column sums. As in the numerical
example, the conditional expected change is zero since
\[
 \frac{\eta_-}{\eta_++\eta_-}(\eta_+\Gamma)+
 \frac{\eta_+}{\eta_++\eta_-}(-\eta_-\Gamma)=0.
\]
At least one further entry becomes integral
and integral entries are never moved. The final matrix $N$ has expectation
$TP$.

It remains to show that we can realise these counts as $T$ assignments.
Replace each pair $e$ by $N_e$ copies of its edge. Each vertex of the
resulting bipartite multigraph has degree $T$. Any $h$ donors are
incident with $hT$ edges and therefore have at least $h$ neighbours.
By Hall's theorem we can find a perfect matching. Removing its edges
reduces every degree by one, so repeating the argument gives $T$ perfect
matchings. Ordering these uniformly at random gives conditional expected
matrix $N/T$ in each year. Taking expectations now gives $P$, as required.
The rounding step is a special case of dependent rounding \cite{round}.
\end{proof}

For instance, if $Tp_e=1$ the pair occurs exactly once in every schedule
produced by the construction. For comparison, a pair occurring twice with
probability $1/2$ and not at all with probability $1/2$ would have the
same expected count.
Algorithm~1 summarises how the two steps preserve the assignment rules.

\begin{center}\begin{minipage}{.95\linewidth}
\textbf{Algorithm 1. From annual probabilities to a schedule}
\begin{algorithmic}[1]
\State $M\gets TP$, \quad $L_0\gets\lfloor M\rfloor$, \quad $U_0\gets\lceil M\rceil$
\While{some entry of $M$ is fractional}
 \State Find a cycle of fractional entries with alternating sign matrix $\Gamma$
 \State $\eta_+\gets\max\{x\ge0:L_0\le M+x\Gamma\le U_0\}$
 \State $\eta_-\gets\max\{x\ge0:L_0\le M-x\Gamma\le U_0\}$
 \State Set $M\gets M+\eta_+\Gamma$ with probability $\eta_-/(\eta_++\eta_-)$, else $M\gets M-\eta_-\Gamma$
\EndWhile
\For{$t=1,\ldots,T$}
 \State Find a perfect matching $X^t$ on positive entries and set $M\gets M-X^t$
\EndFor
\State \Return a uniform random reordering of $(X^1,\ldots,X^T)$
\end{algorithmic}
\end{minipage}\end{center}

Algorithm~1 requires at most $|S|$ cycle updates followed by $T$
matching calls. Appendix~\ref{app:computing} discusses arithmetic and output costs.

\begin{corollary}\label{cor:cost}
\leanmark Let $P\in\B(S)$. A repeat-free distribution on schedules with annual
marginal matrix $P$ in each year exists exactly when
\[
                  \boxed{p_e\le 1/T\quad\text{for every }e\in S.}
\]
More generally the least expected repeat count
at $P$ is
\begin{equation}\label{eq:cost}
             C_T(P)=\sum_{e\in S}\pos{Tp_e-1}.
\end{equation}
\end{corollary}
\begin{proof}
For each edge, $\E\pos{N_e-1}$ is at least both $0$ and $Tp_e-1$.
The function $(x-1)_+$ is affine between consecutive integers. Rounding
$Tp_e$ to its floor or ceiling with mean $Tp_e$ therefore gives
$\E\pos{N_e-1}=\pos{Tp_e-1}$. Lemma~\ref{lem:round} does this for all pairs at once.
Zero expected count is equivalent to no repeats almost surely.
\end{proof}

To interpret~\eqref{eq:cost}, suppose Alice draws Eve with probability
$2/3$ in each of three years. She gives Eve two gifts in expectation.
Only one can be a first gift, so the pair contributes at least one
expected repeat. We can make the same calculation separately for each
pair. What makes the sum in~\eqref{eq:cost} exact is that
Lemma~\ref{lem:round} attains \emph{all} these bounds in the same
distribution, while ensuring that everyone gives and receives one
gift each year.

Return to Table~\ref{tab:names} with two Christmases to plan.
Under either procedure just two pairs have annual probability above $1/2$. Alice draws Eve
and Ben draws Fran with probability $2/3$ each. Each pair therefore
contributes at least $2(2/3)-1=1/3$ expected repeats. Hence~\eqref{eq:cost} gives
$2/3$, as we found directly in Section~1. The first procedure has
the very same annual probabilities, yet gives one expected repeat.
Equation~\eqref{eq:cost} tells us the best we can do at $P$.
We return in Section~\ref{sec:risk} to the question this leaves open.
If we attain this minimum, how small can we make the probability of
any repeat?

Without marginal requirements a deterministic optimum can also be found
by a minimum-cost flow. Give each donor supply $T$ and each recipient demand
$T$. On each edge the first unit represents the first gift and costs
nothing. Each of the remaining $T-1$ units costs one, since it represents
a repeat.
Equivalently, minimise~\eqref{eq:cost} over $\B(S)$ and round. A deterministic
schedule no worse than the expectation exists, and no schedule can improve
the relaxation. Since the cost is affine within the original integer
bounds, at each rounding step at least one of the two choices leaves
the cost unchanged or decreases it.

\subsection{The effect of the planning horizon on marginal fairness}

We now return to the restrictions in Table~\ref{tab:names}. To avoid
a repeat over two years Alice must give once to Dan and once to Eve.
Similarly, Ben must give once to Dan and once to Fran. Between them
they account for \emph{both} presents to Dan. Thus, although Cara may
draw Dan in a single exchange, she cannot draw him in either year of
a repeat-free schedule.

This example suggests two related questions. For how many years can we
avoid repeats? Given that we can do so for $T$ years, what is the
largest minimum probability we can still guarantee to each of the
originally supported pairs?

A repeat-free schedule is precisely a decomposition of a spanning
$T$-regular bipartite subgraph (a $T$-factor) into $T$ edge-disjoint
perfect matchings. The union gives the factor, and the last step of
Lemma~\ref{lem:round} proves the converse. Let $K$ be the largest
feasible repeat-free horizon. For each integer $1\le T\le K$,
Corollary~\ref{cor:cost} gives the following programme for the best
attainable floor,
\[
 \begin{aligned}
 f_T=\max_{P,f}\quad & f\\
 \text{subject to}\quad & P\in\B(S),\\
 & f\le p_e\le 1/T\qquad(e\in S),\\
 & f\ge0.
 \end{aligned}
\]
For $I\subseteq L,J\subseteq \mathcal R$ write $a$ for the number of supported
edges from $I$ to $\mathcal R\setminus J$, $b$ for the number from $L\setminus I$
to $J$, and $\delta=|I|-|J|$. All cut minima below range over these pairs.

\begin{figure}[htbp]\centering
\includegraphics[width=.88\linewidth]{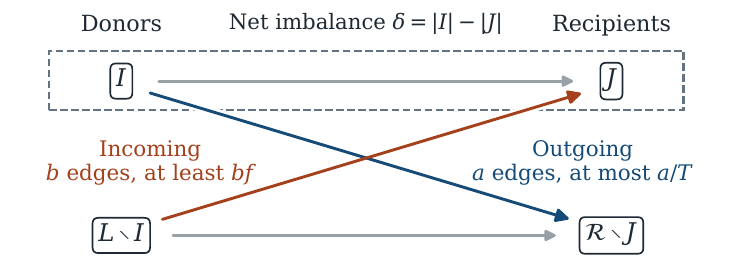}
\caption{A cut in the bipartite support. The dashed boundary separates
$I,J$ from their complements. Only the two crossing flows contribute to
the difference between supply and demand inside the boundary.
For $I=\{\text{Alice},\text{Ben}\}$ and $J=\{\text{Dan}\}$ the two
outgoing edges are Alice--Eve and Ben--Fran. Only Cara--Dan enters.
Thus $a=2$, $b=1$ and $\delta=1$.}
\label{fig:cut}
\end{figure}

Think of the donors in $I$ and the recipients in $J$ as one side of
a cut (Figure~\ref{fig:cut}). The donors supply $|I|$ units while the
recipients absorb $|J|$. The net flow leaving this side of
the cut is therefore $\delta$. If $\delta<0$, there is a net inflow.
At most $a/T$ can leave, but at least $bf$ must enter across the opposite
boundary. Consequently the net flow across the cut cannot exceed $a/T-bf$.

\begin{proposition}[Cut test]\label{prop:cut}
\leanmark The horizon and floor are given by
\begin{align}
 K&=\left\lfloor\min_{\delta>0}a/\delta\right\rfloor,\label{eq:k}\\
 f_T&=\min\left\{\frac1T,\ \min_{b>0}\frac{a/T-\delta}{b}\right\}
             \qquad (1\le T\le K).\label{eq:floor}
\end{align}
In particular $f_T$ is non-increasing. For every $T<K$ it is positive.
At $T=K$ it vanishes exactly when some cut with $b>0$ has $a=K\delta$.
\end{proposition}

\begin{proof}
Subtract $f$ from each supported entry. Donor supplies become $1-fd_i$,
recipient demands $1-fc_j$, and each supported edge has capacity $1/T-f$.
The necessary cut inequalities are
\begin{equation}\label{eq:cut}
          \delta\le a/T-bf.
\end{equation}
Indeed, the original flow out of $I$ towards $\mathcal R\setminus J$ minus the
flow from $L\setminus I$ into $J$ is $\delta$. Conversely assume
$0\le f\le1/T$ and all these inequalities. Taking $I=L\setminus\{i\},J=\mathcal R$
or $I=\varnothing,J=\{j\}$ shows that the residual supplies and demands
are nonnegative. They have equal totals. Join a source to the rows and
the columns to a sink with these supplies and demands as capacities.
The cut with $I,J$ on the source side requires residual supply in $I$
minus residual demand in $J$ to be at most $a(1/T-f)$. Since
$\sum_{i\in I}d_i-\sum_{j\in J}c_j=a-b$, this is precisely
\eqref{eq:cut}. Max-flow min-cut \cite{flow} gives sufficiency.

Setting $f=0$ removes the lower bounds on the pairs. By
Corollary~\ref{cor:cost} the remaining constraints are exactly those
for a repeat-free schedule. When $\delta\le0$ the inequality is now
automatic. Each cut with $\delta>0$ requires $T\le a/\delta$. Taking the largest possible integer
gives~\eqref{eq:k}, the bipartite factor threshold \cite{frac}.
For a feasible $T$, only cuts with $b>0$ further restrict $f$.

For $T<K$, consider $(1-\varepsilon)P_K+\varepsilon P^U$, where $P_K$
is feasible at $K$. Each entry on $S$ is positive for $\varepsilon>0$.
Since $1/K<1/T$, a sufficiently small $\varepsilon$ preserves the
upper bound $1/T$ on every entry. The remaining statements follow from
\eqref{eq:floor}.
\end{proof}

Consider the cut in Figure~\ref{fig:cut} with Alice and Ben on the
donor side of the dashed region and Dan on the recipient side.
With $T=2$ the inequality becomes $1\le 2/2-f$, forcing $f=0$.
This is precisely the exclusion of Cara's gift to Dan that we
found by inspection. Only $\slotA$ and $\slotB$ remain, in either order.
This explains why $f_1=1/3$ but $f_2=0$.

It is important here that $S$ was defined for a \emph{single} year.
Had we deleted Cara--Dan on discovering that this pair could no longer
occur, the zero floor would have gone undetected.

To compute $K$ we need not enumerate the cuts. By
Corollary~\ref{cor:cost} we can minimise $\max_e p_e$ over $\B(S)$
and take the integer part of the reciprocal of the optimum. We can then
solve the above linear programme for $f_T$. In the $d$-regular case,
$K=d$ and $f_T=1/d$ for every $1\le T\le d$.

\section{Optimising repeat probability and expected repeat count}\label{sec:risk}

In the six-person example, insisting on the annual floor $1/3$ rules
out a guarantee of no repeats. We now allow a repeat with probability
at most $r$, where $0\le r\le1$, and minimise the expected number of
repeats subject to this restriction.

\subsection{The natural schedule-based formulation}\label{sec:natural}

The procedures in Table~\ref{tab:choices} specify a list of possible
plans and a probability for each plan. We can use precisely this
description as the basis of a linear programme. Let
$\mathcal H_T=\Omega(G)^T$ be the set of all feasible ordered schedules,
including those with repeats. For each $h\in\mathcal H_T$ introduce a
continuous variable $\lambda_h$ giving the probability of selecting
schedule $h$. Since exactly one schedule is chosen,
\[
        \sum_{h\in\mathcal H_T}\lambda_h=1,\qquad
        \lambda_h\ge0\quad(h\in\mathcal H_T).
\]

For a given schedule $h$, let $a_e(h)$ count the years in which pair
$e$ occurs and put $R(h)=\sum_{e\in S}(a_e(h)-1)_+$. These quantities
are known before solving the model. The expected number of uses of
pair $e$ is $\sum_h a_e(h)\lambda_h$. Dividing by $T$ gives its average
annual probability. To guarantee a floor $f$ we therefore impose
\begin{equation}\label{eq:natural}
 p_e=\frac1T\sum_{h\in\mathcal H_T}a_e(h)\lambda_h\ge f
                 \qquad(e\in S).
\end{equation}
A uniform reordering of the selected schedule gives this probability
in each individual year. It changes neither the number of repeats nor
whether there is a repeat.

Each listed plan in Table~\ref{tab:choices} allows two equally likely
orders for the return gifts. Neither affects Cara's gifts to Dan. Her
counts in the first procedure are $0,0,2$, giving $2/(3\cdot2)=1/3$.
In the second she gives to Dan once in four of the six plans, giving
$4/(6\cdot2)=1/3$.

We next add the probabilities of the schedules containing at least one
repeat. The upper bound on repeat probability is simply
\[
             \sum_{\substack{h\in\mathcal H_T\\ R(h)>0}}\lambda_h\le r.
\]
Each such schedule contributes its probability only once to this sum.
In the objective a schedule with three repeats must contribute three
times as much as a schedule with one repeat of the same probability.
Consequently we minimise
\[
                    \sum_{h\in\mathcal H_T} R(h)\lambda_h .
\]

Both repeat criteria and all the constraints are linear in the schedule
probabilities. However, for $m=|\Omega(G)|$
there are $m^T$ ordered schedules. We can combine schedules differing
only in the order of the years. This amounts to choosing $T$ assignments
from $m$ possibilities with repetition allowed, giving
$\binom{m+T-1}{T}$ multisets. For five people with only self-gifts excluded,
$D_5=44$. Over three years we have $44^3=85\,184$ ordered schedules
and $\binom{46}{3}=15\,180$ multisets.

The difficulty lies in the number of variables.\footnote{The choice of
variables also matters in Sudoku~\cite{sudoku}. There, one variable
per cell gives a small model in which the distinctness constraints are
awkward to express linearly.}
For the risk constraint, however, all schedules containing a repeat
enter with the same coefficient. Can we use this observation to
dispense with the individual schedule probabilities?

\subsection{A compact linear programming formulation}

Recall the coin toss in Section~1. We toss the coin once for the
entire $T$-year period. With probability $1-q$ we insist
on a repeat-free schedule. With probability $q$ we take what we shall
call the residual branch. Here we allow repeats, although the schedule
we draw may still be repeat-free. The linear programme chooses $q$.

\begin{table}[htbp]\centering\small
\caption{Decision variables in the compact formulation. The index
$e=(i,j)$ runs over supported pairs.}\label{tab:vars}
\begin{tabular}{@{}lp{.75\linewidth}@{}}\toprule
Variable & Interpretation\\\midrule
$q$ & Probability of selecting the branch in which repeats are permitted.
It bounds the probability of any repeat from above.\\
$p^0_e$ & Probability that we select the repeat-free branch and use pair $e$ in a uniformly chosen year.\\
$p^1_e$ & Corresponding joint probability for the residual branch.\\
$z_e$ & Upper bound on the expected number of repeats of $e$ in the schedule we construct.\\\bottomrule
\end{tabular}
\end{table}

\begin{figure}[htbp]\centering
\includegraphics[width=.92\linewidth]{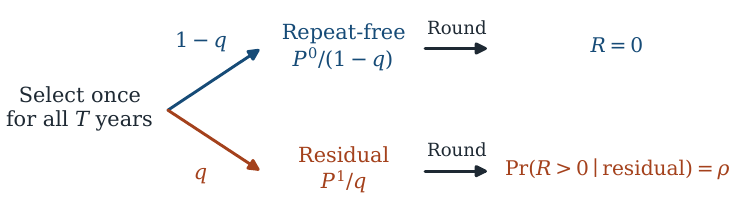}
\caption{The branch is chosen once. Within it we apply Algorithm~1
to the indicated conditional probability matrix. A branch with zero
probability is omitted. For $q>0$, the probability of any repeat is
$q$ times the conditional probability of a repeat in the residual
branch. It can be strictly smaller than $q$.}\label{fig:branches}
\end{figure}

Write $\rho$ for the conditional probability of at least one repeat
given that we have chosen the residual branch, when $q>0$. The overall
probability is then $q\rho$ (Figure~\ref{fig:branches}). Requiring
$q\le r$ suffices, although a residual schedule may itself have no
repeat. We shall show that imposing this bound on $q$ does not increase
the minimum expected count.

\paragraph{Maintaining annual probabilities.}
Consider the second procedure in Table~\ref{tab:choices}. Place the
four plans containing $\slotC$ in the residual branch, so $q=4/6=2/3$.
In three of these four plans Alice draws Eve in year one. The probability
that we select this branch \emph{and} Alice draws Eve is therefore
\[
         p^1_{\text{Alice,Eve}}=\frac23\cdot\frac34=\frac12.
\]
The other two plans contribute $(1/3)(1/2)=1/6$, giving Alice her
usual probability of $2/3$. The same calculation holds in year two.

Suppose we had introduced variables for the two conditional
probabilities of Alice drawing Eve. In order to calculate her annual
probability we would have to multiply each of these variables by
another unknown, namely $1-q$ or $q$. This would introduce products
of variables into our formulation. Taking the \emph{joint}
probabilities in Table~\ref{tab:vars} as our decision variables
avoids this difficulty. Since $p_e=p^0_e+p^1_e$, constraint~\eqref{eq:natural}
now takes the form
\[
                   p^0_e+p^1_e\ge f\qquad(e\in S).
\]

\paragraph{Giving and receiving one gift.}
Conditional on selecting either branch, every donor gives exactly one
gift per year. Multiplying the two row sums by the respective branch
probabilities gives
\[
       \sum_j p^0_{ij}=1-q,\qquad \sum_j p^1_{ij}=q
                      \qquad(i\in L).
\]
The corresponding column sums have the same values since each recipient
receives one gift. Using weighted probabilities keeps these equations
linear even though $q$ is itself a decision variable.

\paragraph{Preventing repeats in the first branch.}
When $q<1$ the conditional annual probability of pair $e$ in this
branch is $p^0_e/(1-q)$. By Corollary~\ref{cor:cost} we require
\[
                 \frac{p^0_e}{1-q}\le\frac1T,
          \qquad\text{or equivalently}\qquad Tp^0_e\le1-q.
\]
The linear inequality remains valid at $q=1$, when $P^0$ is zero.

\paragraph{Counting repeats in the residual branch.}
For $q>0$, Corollary~\ref{cor:cost} gives the smallest expected
contribution of pair $e$, including the probability of this branch, as
\[
          q\pos{T\frac{p^1_e}{q}-1}=\pos{Tp^1_e-q}.
\]
Consider Cara giving to Dan in Table~\ref{tab:choices}. In each
procedure put precisely the plans containing a repeat in the residual
branch. In this example $q$ therefore equals the actual repeat probability.
In either procedure Cara draws Dan precisely when we choose column
$\slotC$, which occurs only in this branch. Hence
$p^1_{\text{Cara,Dan}}=1/3$ in both procedures.

In the first procedure this branch has probability $q=1/3$. Cara
draws Dan twice whenever we take it. In the second it has probability
$q=2/3$ and she draws him just once whenever we take it. Her contribution
to the expected repeat count is therefore $(2/3-1/3)_+=1/3$ in the
first procedure and $(2/3-2/3)_+=0$ in the second. Alice giving to Eve
and Ben giving to Fran each contribute $1/3$ under either procedure.
This accounts for the whole difference in Table~\ref{tab:six}.

To represent the positive part we impose $z_e\ge Tp^1_e-q$ and
$z_e\ge0$ and minimise $\sum_e z_e$. At an optimum of this expected-count problem each $z_e$ equals
$\pos{Tp^1_e-q}$, since we could reduce any larger value. This is
exactly the contribution of pair $e$ under the constructed distribution,
including when $q=0$.

\paragraph{Equivalence of the formulations.}
The argument applies more generally when the organiser specifies a
nonempty polytope $\mathcal F\subseteq\B(S)$ of acceptable annual
matrices. For example, we may prescribe a single matrix. Write
$C_T(\mathcal F,r)$ for the optimal value of the natural formulation
with $P\in\mathcal F$ in place of the floor in~\eqref{eq:natural},
taking the value $+\infty$ if infeasible.

\begin{theorem}[Compact formulation for repeat risk]\label{thm:risk}
\leanmark For fixed eligibility $C_T(\mathcal F,r)$ is the optimal value of the following programme.
\begin{equation}\label{eq:lp}
\begin{aligned}
 \min_{P^0,P^1,z,q}\quad &\sum_{e\in S}z_e\\
 \text{subject to}\quad
 &0\le q\le r,\quad P^0,P^1\ge0,\quad P^0+P^1\in\mathcal F,\\
 &\sum_j p^0_{ij}=1-q,\quad\sum_j p^1_{ij}=q &&(i\in L),\\
 &\sum_i p^0_{ij}=1-q,\quad\sum_i p^1_{ij}=q &&(j\in\mathcal R),\\
 &Tp^0_e\le1-q,\quad z_e\ge Tp^1_e-q,\quad z_e\ge0 &&(e\in S).
\end{aligned}
\end{equation}
Only supported entries are variables. A feasible solution implements
annual marginals $P^0+P^1$ with $\Prb(R(N)>0)\le q\le r$.
The first inequality may be strict. Minimising $q$ instead gives the
least attainable repeat probability whenever the budget is feasible.
\end{theorem}

\begin{proof}
We first obtain a feasible LP solution from a distribution on schedules.
We then construct a distribution from any feasible solution without
exceeding either its repeat probability bound or its objective value.

Given any admissible distribution, let $B=\{R(N)>0\}$, $q=\Prb(B)$,
$P^0=\E[N\1_{B^c}]/T$ and $P^1=\E[N\1_B]/T$. All row and column sums
have the stated scaling. Since $N_e\le1$ on $B^c$, the first branch
satisfies $Tp^0_e\le1-q$. Moreover
$\E[\pos{N_e-1}\1_B]\ge\max(0,Tp^1_e-q)$. Choosing the right-hand
side for $z_e$ gives a feasible solution with no higher expected count.

Conversely, select a branch as in Figure~\ref{fig:branches} and apply
Algorithm~1 to its conditional matrix. Branches of probability zero are
omitted. The first branch is repeat-free by Corollary~\ref{cor:cost}.
The unconditional annual marginals are $P^0+P^1$ and repeats can occur
only in the residual branch. When $q>0$ its contribution to the
expected count is
\[
 q C_T(P^1/q)=\sum_e\pos{Tp^1_e-q}\le\sum_e z_e.
\]
For $q=0$ the contribution is zero. This proves equivalence of feasibility
and equality of the optimal values. The first construction sets $q$
equal to the actual repeat probability and the second achieves risk at
most $q$. Hence minimising $q$ gives the least attainable repeat probability.
\end{proof}

Observe that several distributions over schedules may give rise to
the same solution of~\eqref{eq:lp}. We need only recover one which
attains the optimum. Table~\ref{tab:variables} compares the numbers
of variables required in the five-person example.

\begin{table}[!htbp]\centering\small
\caption{Decision variables for five participants over three years with
only self-gifts excluded. The first two rows count schedule variables with and without
year order. All rows use the same annual floor and repeat probability bound.}\label{tab:variables}
\begin{tabular}{@{}llr@{}}\toprule
Representation & Calculation & Variables\\\midrule
Ordered schedules & $44^3$ & $85\,184$ \\
Unordered multisets & $\binom{46}{3}$ & $15\,180$ \\
Weighted pair probabilities & $3\cdot20+1$ & 61 \\
 
\bottomrule\end{tabular}
\end{table}

\begin{remark}
It would be incorrect to read off the repeat probability from $q$
after minimising the expected count. For example, if $P$ admits a
repeat-free implementation and $r=1$, we can set $q=1$, $P^1=P$
and $P^0=0$ and still obtain no repeats. At the other extreme, if $T>K$
then any feasible solution requires $q=1$.
\end{remark}

For a prescribed floor $f$ the constraints $p^0_e+p^1_e\ge f$ give a model with $3|S|+1$
variables and $4n+3|S|$ rows before presolve, excluding variable bounds.
The branch equations already enforce the total row and column sums.
In Table~\ref{tab:variables} each of five donors has four supported
recipients. Each of the 20 pairs requires two joint probabilities and
one excess variable. Together with the single branch probability $q$
this gives $3\cdot20+1=61$ variables. Extending the horizon changes coefficients
in~\eqref{eq:lp} but leaves the number of variables and rows unchanged.
An explicit rational polyhedral description of $\mathcal F$ gives polynomial
optimisation time in the total input length.

On its feasible domain the optimal expected count is non-increasing,
convex and piecewise linear in $r$. Increasing the budget relaxes one
bound. To see the remaining assertions, adjoin a variable $y\ge\sum_e z_e$
and project the feasible polyhedron onto $(r,y)$. The resulting polyhedron
is the epigraph of the value function, whose lower boundary consists of
finitely many linear pieces.

An organiser may already have chosen the annual marginal matrix. We
can also determine how much probability can be assigned to repeat-free
schedules while preserving this matrix.

\begin{corollary}[A test at prescribed marginals]\label{cor:risk}
\leanmark Fix $P\in\B(S)$ and $\lambda\in[0,1]$. Probability at least $\lambda$ of a repeat-free schedule
is attainable if and only if every cut satisfies
\[
 \lambda\delta\le \sum_{e\in S\cap(I\times(\mathcal R\setminus J))}
                       \min(p_e,\lambda/T).
\]

\end{corollary}
\begin{proof}
Suppose the probability of avoiding repeats is $u\ge\lambda$. If
$u>0$, assign each repeat-free outcome to the first branch with
conditional probability $\lambda/u$. Otherwise leave this branch empty.
Its probability is then $\lambda$. Write $Q$ for its weighted contribution
to $P$. Since each pair occurs at most once in this branch, we require
\[
 \sum_j Q_{ij}=\lambda,\qquad \sum_i Q_{ij}=\lambda,\qquad
 0\le Q_{ij}\le\min\{p_{ij},\lambda/T\}.
\]
Conversely, $P-Q$ is nonnegative with row and column sums $1-\lambda$.
Theorem~\ref{thm:risk} implements these two branches with $q=1-\lambda$.
To find $Q$, use the network in Proposition~\ref{prop:cut}, now with
supply and demand $\lambda$ at each donor and recipient and the displayed
upper bounds as edge capacities. The excess supply in $I$ over demand
in $J$ is $\lambda\delta$. Requiring this to fit through the edges
from $I$ to $\mathcal R\setminus J$ gives exactly the stated cut test.
\end{proof}

\subsection{Implementing the compact formulation in AMPL}\label{sec:ampl}

We can now recover the two answers in Table~\ref{tab:six}. The smallest
possible repeat probability is $1/3$. At this budget the minimum expected
count is one. With budget one it falls to $2/3$. The AMPL model below
finds these values by changing the objective and the risk bound.

In~\eqref{eq:lp} we use only the supported pairs $S$, listed here in
\texttt{E}. Including even one unsupported pair would make any positive
floor infeasible. The objective \texttt{Risk} minimises the probability of
any repeat, while \texttt{Count} minimises the expected number of repeats
within the specified budget.

The variables \texttt{G}, \texttt{H} and \texttt{q} correspond to
$P^0$, $P^1$ and $q$, respectively. The first four sets of constraints
specify the row and column sums. The constraint \texttt{safe} prevents
repeats in the first branch, \texttt{guarantee} imposes the floor
$f$ (\texttt{lower}) and \texttt{extra} gives the lower bound on
each \texttt{z} variable. The parameter \texttt{budget} specifies $r$.

\smallskip
\noindent\begin{minipage}{\linewidth}\small
\begin{verbatim}
param n integer >= 2;
set V := 1..n;
set E within V cross V;
param T integer >= 1;
param lower >= 0 default 0;
param budget >= 0, <= 1 default 1;
var q >= 0, <= budget;
var G {E} >= 0;
var H {E} >= 0;
var z {E} >= 0;
subject to safe_row {i in V}: sum {(i,j) in E} G[i,j] = 1-q;
subject to safe_col {j in V}: sum {(i,j) in E} G[i,j] = 1-q;
subject to residual_row {i in V}: sum {(i,j) in E} H[i,j] = q;
subject to residual_col {j in V}: sum {(i,j) in E} H[i,j] = q;
subject to safe {(i,j) in E}: T*G[i,j] <= 1-q;
subject to guarantee {(i,j) in E}: G[i,j]+H[i,j] >= lower;
subject to extra {(i,j) in E}: z[i,j] >= T*H[i,j]-q;
minimize Count: sum {(i,j) in E} z[i,j];
minimize Risk: q;
\end{verbatim}

\end{minipage}\par\smallskip

The following data reproduce the introductory
exchange, numbering Alice through Fran from 1 to 6. In particular,
$(3,4)$ denotes Cara giving to Dan.

\noindent\begin{minipage}{\linewidth}\small
\begin{verbatim}
param n := 6; param T := 2;
param lower := 0.3333333333333333; param budget := 1;
set E := (1,4) (1,5) (2,4) (2,6) (3,4) (3,5) (3,6)
         (4,2) (4,3) (5,1) (5,3) (6,1) (6,2);
\end{verbatim}

\end{minipage}\par

With $T=2$ and $f=1/3$, \texttt{six.run} checks the minimum risk
against $1/3$ to within $10^{-7}$. We set the tight budget directly
to $1/3$ to avoid carrying numerical error into the next solve.

To sample a schedule, select the repeat-free branch
with probability $1-q$ or the residual branch with probability $q$.
Omit any branch of probability zero. Divide the selected matrix by its
branch probability and apply Algorithm~1.

\subsection{The trade-off between repeat probability and expected count}\label{sec:family}

For the six friends we can reduce the expected number of repeats from
one to $2/3$ by allowing the probability of any repeat to rise from
$1/3$ to $2/3$. What can we achieve between these two extremes?
We shall answer this question for a family of exchanges, keeping
every annual pair probability fixed as the risk budget varies.

Consider the pairs Alice--Eve and Ben--Fran. Inspecting
Table~\ref{tab:names}, we see that at least one of these pairs occurs
each year and that \emph{both} occur whenever Cara gives to Dan.
The two pairs form a matching. We now replace this matching by one
of size~$k$.

\begin{figure}[htbp]\centering
\includegraphics[width=.94\linewidth]{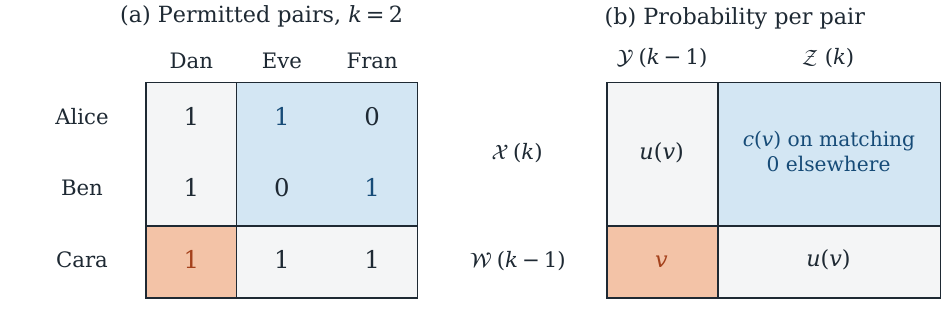}
\caption{Panel (a) shows eligibility for the six friends, with a 1
for each permitted pair. Panel (b) shows the proposed marginal
probabilities for the general family, with group sizes in brackets.
In the upper right block only the matching edges are permitted.}
\label{fig:blocks}
\end{figure}

For an integer $k\ge2$, replace Alice and Ben
by a set $\mathcal X$ of $k$ donors, and Cara by a set $\mathcal W$ of
$k-1$ donors. On the recipient side replace Dan by $\mathcal Y$ of
size $k-1$, and Eve and Fran by $\mathcal Z$ of size $k$.
The special role of Cara giving to Dan is now played by any gift
from $\mathcal W$ to $\mathcal Y$.

Each donor
in $\mathcal X$ can give to everyone in $\mathcal Y$ but has just one
recipient in $\mathcal Z$, different for each donor. Donors in
$\mathcal W$ can give to anyone in the other group. With the ordering
in Figure~\ref{fig:blocks}, the eligibility matrix in this direction is
\[
 B_k=\begin{pmatrix}
 \1_{k\times(k-1)}& I_k\\
 \1_{(k-1)\times(k-1)}& \1_{(k-1)\times k}
 \end{pmatrix}.
\]
Here the subscripted ones denote all-one matrices and $I_k$ is the
identity. As before, the two groups of $2k-1$ participants are distinct.
For the return gifts, allow $k$ consecutive cyclic shifts between
groups. Choosing $T\le k$ of these shifts uniformly without replacement gives every
allowed reverse pair annual probability $1/k$ with no repeats.

To see the reason for choosing the block sizes in Figure~\ref{fig:blocks},
notice that there are $k$ donors in $\mathcal X$ but only $k-1$
recipients in $\mathcal Y$. Hence at least one of the $k$ matching
edges must be used in each year. More generally, if $d$ donors in
$\mathcal W$ give to $\mathcal Y$, precisely $k-1-d$ recipients in
$\mathcal Y$ are left for the donors in $\mathcal X$. Hence exactly~$1+d$ matching edges are used. In particular, over $k$ years
even one gift from $\mathcal W$ to $\mathcal Y$ forces a repeat on
the matching.

There are $b=(k-1)^2$ pairs from $\mathcal W$ to $\mathcal Y$. Give
each of them annual probability $v$. Taking expectations in the
preceding calculation gives a total of $1+bv$ on the matching edges.
Dividing this total equally and distributing each donor's remaining
probability equally gives the following probabilities per allowed pair,
\begin{equation}\label{eq:block}
 p_{\mathcal W\mathcal Y}=v,\qquad
 p_{\mathcal X\mathcal Z}=c(v)=\frac{1+bv}{k},\qquad
 p_{\mathcal X\mathcal Y}=p_{\mathcal W\mathcal Z}=u(v)=\frac{1-c(v)}{k-1}.
\end{equation}
For $0\le v\le1/(k-1)$ these values are nonnegative. For donors in
$\mathcal X$ and recipients in $\mathcal Z$ the sum is $(k-1)u(v)+c(v)$.
For the other rows and columns it is $(k-1)v+ku(v)$. Both sums equal one. Any interior choice gives positive probability to every
eligible pair. At $v=0$ all positive probabilities are $1/k$, so
Corollary~\ref{cor:cost} gives a repeat-free schedule of length $k$.
No longer schedule is possible since each donor in $\mathcal X$ has
only $k$ choices.

\begin{proposition}\label{prop:block}
\leanmark For the two-group exchange,
\[
 f_1=\frac1{2k-1},\qquad
 f_T=\frac{k-T}{T(k-1)^2}\quad(2\le T\le k).
\]
\end{proposition}
\begin{proof}
Each donor in $\mathcal W$ has $2k-1$ possible recipients, so
$f_1\le 1/(2k-1)$. To attain equality set $v=1/(2k-1)$
in~\eqref{eq:block}. Then $u(v)=v$ and $c(v)=k/(2k-1)$.

For $T\ge2$, the cut at $\mathcal X,\mathcal Y$ gives $1+b f_T\le k/T$.
Taking $v=(k/T-1)/b$ gives $c(v)=1/T$ and
$u(v)=(T-1)/(T(k-1))$. We have $u(v)\ge v$ since
$(T-1)(k-1)\ge k-T$, and $u(v)\le1/T$ since $T\le k$.
The reverse block satisfies the same bounds.
\end{proof}

\paragraph{Ten participants over three Christmases.}
Take $k=T=3$ and require the largest single-year marginal probability
floor, $f=f_1=1/5$.
The two donors in $\mathcal W$ can each give to either of the two
recipients in $\mathcal Y$. There are $b=4$ such pairs, so we require
at least $\mu=3\cdot4/5=12/5$ gifts between these sets in expectation.
Each such gift forces an extra use of a matching edge. They can occur
only in schedules with repeats, and even then there can be at most six
of them. Hence the risk is at least $(12/5)/6=2/5$.

How many of these gifts can be first occurrences of their respective
pairs? There are only four pairs and they can occur only in schedules
with repeats. Thus, if the repeat probability is at most $r$, the
expected number of first occurrences is at most $4r$. In addition to
the $12/5$ expected repeats required on the matching we therefore
require at least $(12/5-4r)_+$ between $\mathcal W$ and $\mathcal Y$.
Theorem~\ref{thm:family} shows that we can attain both bounds on the
expected count at once. Raising the risk budget from $2/5$ to $3/5$
reduces the minimum expected count from $3.2$ to $2.4$. Beyond $3/5$
there is nothing more to gain, since the second term has fallen to zero.

\begin{center}\small
\begin{tabular}{@{}lrrrrrr@{}}\toprule
Risk budget $r$ & 0.40 & 0.45 & 0.50 & 0.55 & 0.60 & 1.00 \\
Minimum expected count & 3.2 & 3.0 & 2.8 & 2.6 & 2.4 & 2.4 \\
 
\bottomrule\end{tabular}
\end{center}

\begin{samepage}
\begin{theorem}[Exact frontier at the longest horizon]\label{thm:family}
\leanmark Let $T=k$, $0\le f\le1/(2k-1)$ and
$\mathcal F_f=\{P\in\B(S):p_e\ge f\ (e\in S)\}$. Put $\mu=kbf$.
The feasible risk budgets are exactly $(k-1)f\le r\le1$. Throughout
this interval,
\begin{equation}\label{eq:front}
       C_k(\mathcal F_f,r)=\mu+\pos{\mu-br}.
\end{equation}
Thus for $f>0$ the minimum expected count is first attainable at $r=kf$.
\end{theorem}
\end{samepage}

\begin{proof}
In a realised schedule let $D_{WY}$ count gifts from $\mathcal W$ to $\mathcal Y$. Then
$\E D_{WY}\ge\mu$ and $D_{WY}\le k(k-1)$. Exactly $k+D_{WY}$ gifts must pass through
the $k$ matching edges, giving at least $D_{WY}$ repeats there. In particular
$D_{WY}=0$ on any repeat-free schedule, so
$\mu\le k(k-1)\Prb(R(N)>0)$. The $b$ edges from $\mathcal W$ to $\mathcal Y$ can account
for at most $b\1_{\{R(N)>0\}}$ distinct uses. Their expected excess is at
least $\max(0,\mu-br)$. These repeats occur on different edges from
the matching repeats, so we can add the two bounds.

If $f=0$, use $v=0$. Otherwise take $q=\min(r,kf)$, which lies between
$(k-1)f$ and $kf$. With probability $1-q$ use the matrix at $v=0$, and
with probability $q$ use $v=f/q$. Round and shuffle within each branch by
Lemma~\ref{lem:round}. The mixture has matrix~\eqref{eq:block} at $v=f$
since each probability in~\eqref{eq:block} is affine in $v$. It meets the floor since $u(f)\ge f$ and $c(f)\ge1/k$.
In the second branch $1/k\le v\le1/(k-1)$. Each matching edge is used
at least once because $kc(v)\ge1$. Each edge from $\mathcal W$ to $\mathcal Y$ is used
at least once because $kv\ge1$. The remaining edges incur no repeats
because $ku(v)\le1$. Consequently this branch has repeats with certainty,
and its conditional expected count is
\[
 \underbrace{k(1+bv)-k}_{\text{matching edges}}
 +\underbrace{kbv-b}_{\text{pairs from }\mathcal W\text{ to }\mathcal Y}
 =kbv+(kbv-b).
\]
Multiplying by $q$ and substituting $v=f/q$ gives
$\mu+(\mu-bq)=\mu+(\mu-br)_+$, as required. The reverse block can be kept repeat-free throughout.
\end{proof}

\paragraph{A common annual matrix.}
A particularly useful feature of the construction is that we can
specify the \emph{entire annual marginal matrix} before choosing $r$.
Indeed, set $v=f$ in~\eqref{eq:block} and assign probability $1/k$ to
each supported return pair. The proof of Theorem~\ref{thm:family}
attains the optimum at this same matrix for every feasible $r$.
Consequently, we can move along the whole trade-off curve without
altering any participant's probability of drawing any particular name
in a given year.

For $f>0$, no distribution is feasible below $r_{\min}=(k-1)f$.
From $r_{\min}$ to $kf$ the minimum expected repeat count decreases
linearly with slope $-b$. For $r\ge kf$ it remains at $\mu$.

\begin{example}[Six participants]\label{ex:six}
At $k=T=2$ and $f=1/3$ the smallest repeat probability is $1/3$ and
the minimum expected count is $2/3+(2/3-r)_+$ for $1/3\le r\le1$.
In particular, the first procedure in Table~\ref{tab:choices} attains
the minimum risk and the second attains the minimum count. This also
illustrates a limitation of sequential planning. If the first year
uses $\slotC$, no second assignment avoids a repeat, whereas either
$\slotA$ or $\slotB$ admits a repeat-free continuation.
\end{example}

\begin{figure}[!htbp]
\centering
\includegraphics[width=.98\linewidth]{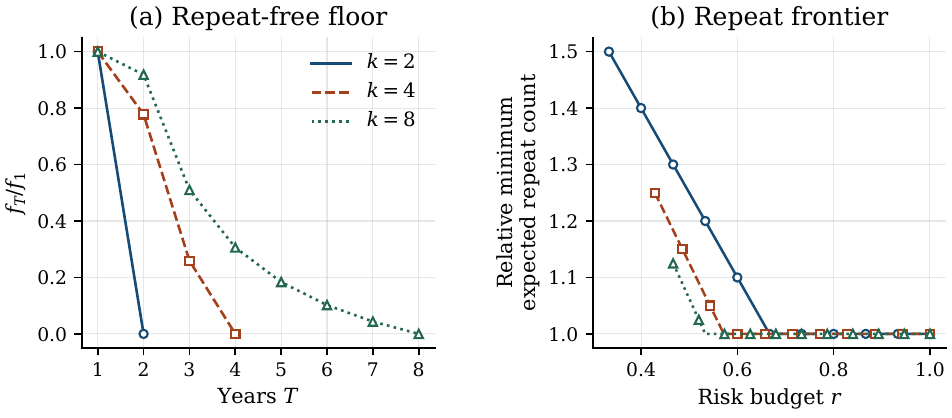}
\caption{Theoretical values for the two-group family (lines) with LP
solutions overlaid (markers). In (a) only integer horizons are meaningful.
In (b) $T=k$ and $f=f_1$. The vertical axis divides the minimum
expected repeat count by its unrestricted minimum $\mu$.
The horizontal axis gives the allowed probability $r$,
which may exceed the realised repeat probability.}
\label{fig:risk}
\end{figure}

Figure~\ref{fig:risk} shows how the floor decreases as the horizon grows. At $T=k-1$ for $k\ge3$, the ratio $f_T/f_1$ is
$(2k-1)/(k-1)^3$. At $T=k$, imposing the smallest feasible repeat probability
for $f>0$ multiplies the unrestricted expected count by $1+1/k$.
For example, the blue curve for $k=2$ in Figure~\ref{fig:risk}(b)
starts at $1.5$, the $50\%$ increase in Table~\ref{tab:family}.
It reaches one at a risk budget of $2/3$.

\begin{table}[!htbp]\centering\small
\caption{Two thresholds at $T=k$ and $f=f_1$. The increase compares
the minimum expected count at minimum risk with the unrestricted minimum.}
\label{tab:family}
\begin{tabular}{@{}rrrrr@{}}\toprule
$k$ & People & Minimum risk & First budget attaining $\mu$ & Increase\\\midrule
2 & 6 & $1/3$ & $2/3$ & 50.0\% \\
3 & 10 & $2/5$ & $3/5$ & 33.3\% \\
4 & 14 & $3/7$ & $4/7$ & 25.0\% \\
8 & 30 & $7/15$ & $8/15$ & 12.5\% \\
 
\bottomrule\end{tabular}
\end{table}

\section{Extensions and computational complexity}\label{sec:limits}

Our construction uses two freedoms. We can reorder the years and we
can use any perfect matching of supported pairs in each year. Requiring
different probabilities in different years removes the first freedom.
Banning reciprocal gifts can remove the second. Finally, we ask what
happens when the list of eligible pairs itself changes from year to year.

\subsection{Prescribed year-specific marginal distributions}

Recall that for two years with the same marginal matrix $P$ we can avoid
repeats if and only if $2p_e\le1$ for every pair $e$
(Corollary~\ref{cor:cost}). Suppose now that we prescribe a matrix $P$
for the first year and a possibly different matrix $Q$ for the second.
The natural generalisation is to require $p_e+q_e\le1$ for every $e$.
This condition is clearly necessary, since a pair can occur at most
once. We show that it is no longer sufficient.

\begin{proposition}[Failure under prescribed yearly marginals]\label{prop:coupling}
\leanmark Even under fixed eligibility, two attainable yearly matrices whose sum
is entrywise at most one need not admit a repeat-free joint distribution.
\end{proposition}
\begin{proof}
Consider five participants with only self-gifts excluded. In
Table~\ref{tab:four} each column gives a complete assignment. To see
where a repeat would arise, choose a column for each year and compare
their entries row by row.

\begin{table}[!htbp]\centering\small
\caption{The two assignments that can receive positive probability under
each prescribed matrix. All four satisfy the eligibility rules in either year.
Each column within a year has probability $1/2$.}\label{tab:four}
\begin{tabular}{@{}lcccc@{}}\toprule
 & \multicolumn{2}{c}{Year 1} & \multicolumn{2}{c}{Year 2}\\
\cmidrule(lr){2-3}\cmidrule(lr){4-5}
Donor & $u$ & $v$ & $w$ & $z$\\\midrule
1 & 2 & 3 & 2 & 3 \\
2 & 1 & 4 & 1 & 4 \\
3 & 4 & 5 & 5 & 1 \\
4 & 5 & 2 & 3 & 5 \\
5 & 3 & 1 & 4 & 2 \\
 
\bottomrule\end{tabular}
\end{table}
In each year prescribe the mean of the two corresponding permutation
matrices as the marginal matrix. Within each year the columns
differ in every row, so every probability is at most $1/2$. Could we
obtain the same marginals using other assignments? In each year the
union of the two matchings forms a single alternating cycle in the
bipartite graph. It has just two perfect matchings. No other
assignment can occur since it would give positive probability to a pair with prescribed probability zero.
The donor rows shared by $(u,w),(u,z),(v,w),(v,z)$ are respectively
$\{1,2\},\{4\},\{3\},\{1,2\}$. Thus every possible pairing repeats an
edge, even with all four permutations allowed in both years.
\end{proof}
Permuting the years uniformly at random, as in Section~5, would give
both years the same matrix $(P+Q)/2$ and hence change the problem.

\subsection{Reciprocal gifts and cycle lengths}

Suppose we wish to exclude the possibility that Alice draws Eve and
Eve draws Alice in the same year. For binary variables this is easily
achieved by adding $x_{ij}+x_{ji}\le1$ for $i<j$ to~\eqref{eq:assignment}.
We now require a directed cycle cover in which every cycle has length at
least three. Deciding whether such a cover exists in an arbitrary
digraph is NP-complete \cite{cycle}. A further difficulty arises if we
apply the same inequalities to the marginal probabilities.
\begin{proposition}[A fractional obstruction]\label{prop:fractional}
\leanmark Pair inequalities together with nonnegativity and the row and column
equations do not describe the convex hull of reciprocal-free assignments.
\end{proposition}
\begin{proof}
Consider the average of the permutation matrices corresponding to $u$
and $v$ in Table~\ref{tab:four}. Since each entry is at most $1/2$,
all the pair inequalities hold. However, $u$ contains the two-cycle
$(1,2)$ and $v$ contains $(2,4)$. By the proof of
Proposition~\ref{prop:coupling} these are the only two assignments
which can occur in a decomposition of the average.
\end{proof}
More generally, to impose a minimum cycle length $\ell$ we can add
$\sum_{e\in C}x_e\le |C|-1$ for each shorter directed cycle $C$.
For $\ell=n$ we obtain the Hamiltonian cycle problem. To implement
prescribed probabilities we require membership of the convex hull
of the permitted covers.

\subsection{Time-varying eligibility and computational complexity}

Let $V$ contain everyone taking part in at least one year. Set $a_{it}=1$
if $i$ takes part in year $t$ and $a_{it}=0$ otherwise. The organiser specifies all participation indicators
and eligibility matrices $A^t$ in advance. They may include exclusions
arising from exchanges completed before the planning period. A rule
that depends on choices made within the plan requires constraints
linking those years. As in Section~3, $x_{ijt}$ indicates
whether $i$ gives to $j$ in year $t$.

To count uses of a pair after the first, introduce a nonnegative variable
$y_{ij}$. We obtain the mixed-integer programme
\begin{equation}\label{eq:mip}
\begin{aligned}
 \min\quad &\sum_{ij} y_{ij}\\
 \text{subject to}\quad
 &\sum_j x_{ijt}=\sum_j x_{jit}=a_{it} &&(i,t),\\
 &x_{ijt}\in\{0,1\},\quad x_{ijt}\le A^t_{ij} &&(i,j,t),\\
 &y_{ij}\ge\sum_t x_{ijt}-1,\quad y_{ij}\ge0 &&(i,j).
\end{aligned}
\end{equation}
We can leave the excess variables $y_{ij}$ continuous. Since we are minimising their sum, at any optimum we have
$y_{ij}=\max\{0,\sum_t x_{ijt}-1\}$, which is integral. If no repeats
are permitted we simply fix each $y_{ij}$ to zero. We may also impose
the restrictions on reciprocal gifts separately for each year.

For small instances we can still introduce a probability variable for
each feasible schedule as in Section~\ref{sec:natural}. In this way we
can prescribe the probabilities for each year jointly, as required by
Proposition~\ref{prop:coupling}. When computing an average conditional
on a donor taking part we must divide by the number of years in which
that donor participates.

With the same participants and eligibility in both years we can decide
in polynomial time whether repeats can be avoided. We check single-year
feasibility and then test whether $K\ge2$. Keeping the participants
fixed but allowing a different eligibility matrix in the second year
changes the complexity of this decision. To see why, consider the disjoint
matching problem studied by Frieze~\cite{frieze}.

Let $G_1$ and $G_2$ be bipartite graphs on the same two vertex classes,
each of size $m\ge 2$. Treat the classes as two groups of participants,
labelled $L_0,\ldots,L_{m-1}$ and $R_0,\ldots,R_{m-1}$. In year $t$,
allow $L_i$ to give to $R_j$ precisely when $L_iR_j$ is an edge of $G_t$.
We must also arrange the return gifts. Require $R_j$ to give to $L_j$
in year one and to $L_{j+1}$ in year two, taking subscripts modulo $m$.
These are the only permitted gifts.

\begin{proposition}[Reduction from disjoint matchings]\label{prop:reduction}
\leanmark
The two-year exchange constructed above excludes self-gifts and admits
a repeat-free schedule if and only if $G_1$ and $G_2$ have edge-disjoint
perfect matchings $M_1$ and $M_2$, with $M_t$ a perfect matching of $G_t$.
\end{proposition}
\begin{proof}
Every gift passes between groups, so nobody can draw their own name.
In a repeat-free schedule the gifts from the first group to the second
match every member of each group exactly once in each year. The two
perfect matchings share no edge, since a shared edge would repeat a gift.

Conversely, use $M_t$ for these gifts in year $t$ and add the prescribed
return gifts. Each return assignment is a bijection and the two give
every $R_j$ different recipients since $m\ge 2$. The forward matchings
are edge-disjoint, so no donor repeats a recipient.
\end{proof}

\begin{corollary}\label{cor:hard}
With explicitly listed yearly graphs, deciding repeat-free feasibility
is NP-complete even for two years with fixed participants and no self-gifts.
\end{corollary}
\begin{proof}
A certificate lists one recipient per donor per year. Given the eligibility
matrices, checking that each list is a permissible permutation and marking
directed pairs to detect repeats takes $O(n^2+nT)$ operations.
Both the certificate size and the verification time are polynomial in
the explicit input size, so the problem belongs to NP.

Frieze~\cite[Theorem 2.1]{frieze} established NP-hardness of the
disjoint matching problem. Class sizes below two can be decided directly.
For $m\ge 2$ we can construct both $2m$ by $2m$ eligibility matrices
in $O(m^2)$ time. Proposition~\ref{prop:reduction} shows that this
transformation preserves the answer, establishing NP-hardness.
\end{proof}

Appendix~\ref{app:latin} gives a related construction using Latin
squares when the horizon is part of the input. Table~\ref{tab:complexity}
summarises the resulting distinctions. In particular, computing an
optimal value with $T$ encoded in binary need not involve writing down
the $nT$ recipient labels of a realised schedule.

\begin{table}[htbp]\centering\small
\caption{Complexity under the stated eligibility rules. Optimisation
entries concern the value. Year-dependent inputs are listed explicitly.}
\label{tab:complexity}
\begin{tabular}{@{}p{.64\linewidth}l@{}}\toprule
Problem & Complexity\\\midrule
Single-year feasibility & Polynomial \cite{hk}\\
Counting feasible assignments & $\#\mathrm{P}$-complete \cite{valiant}\\
Longest repeat-free horizon or two-year feasibility, fixed eligibility & Polynomial (Proposition~\ref{prop:cut})\\
Minimum repeat count, fixed eligibility & Polynomial (Corollary~\ref{cor:cost})\\
Risk-constrained count, fixed eligibility, explicit rational polytope $\mathcal F$ & Polynomial (Theorem~\ref{thm:risk})\\
Two-year repeat-free feasibility, time-varying eligibility & NP-complete (Corollary~\ref{cor:hard})\\
Single-year feasibility without reciprocal gifts & NP-complete \cite{cycle}\\\bottomrule
\end{tabular}
\end{table}

\section{Algorithms for randomised assignments}\label{sec:methods}

Do we want every complete assignment to be equally likely, or do we
want to give each pair a specified probability? Table~\ref{tab:methods}
compares the procedures for these two tasks. They are compatible only
if $P=P^U$. Even then, other distributions may produce the same matrix.

\begin{table}[htbp]\centering\small
\caption{Guarantees for the different procedures. In the last column
$P$ is a specified feasible annual marginal matrix.}
\label{tab:methods}
\begin{tabular}{@{}lll@{}}\toprule
Method & Uniform assignment distribution & Prescribed $P$\\\midrule
Enumeration & With uniform selection & No guarantee\\
Permutation rejection & Conditional on success & No guarantee\\
Completion counts & Exact & No guarantee\\
Shuffled backtracking & No guarantee & No guarantee\\
Random edge scores & No guarantee & No guarantee\\
Lazy switches & In the limit if connected & No guarantee\\
Matching decomposition & No guarantee & Yes\\
Algorithm~1 & No guarantee & Yes, each year\\\bottomrule
\end{tabular}
\end{table}

\subsection{Exact uniform sampling}

Specialised generators are available for unrestricted derangements
\cite{der}. With additional exclusions we could list all $n!$
permutations and choose uniformly from those which are feasible.
Alternatively, having checked feasibility, we could generate independent
uniform permutations until one satisfies the restrictions. Each attempt
succeeds with probability $\per A/n!$ and, conditional on success, the
assignment is uniform even if we limit the number of attempts.

Recall that if Alice draws Dan there is only one way of completing
the first group's assignments, whereas if she draws Eve there are two.
This calculation suggests a way of avoiding rejection. Given the set
$B$ of recipients already assigned, let $w(B)$ denote the number of
ways of assigning the remaining donors, starting with donor $|B|+1$.

\begin{center}
\begin{minipage}{.94\linewidth}
\textbf{Algorithm 2. Exact uniform draw from integer completion counts}
\begin{algorithmic}[1]
\State $w(V)\gets1$
\For{$B\subsetneq V$ in decreasing order of cardinality}
 \State $w(B)\gets\sum_{j\notin B} A_{|B|+1,j}w(B\cup\{j\})$
\EndFor
\If{$w(\varnothing)=0$} \State \Return infeasible \EndIf
\State $B\gets\varnothing$
\For{$i=1,\ldots,n$}
 \State Draw an integer uniformly in $\{0,\ldots,w(B)-1\}$
 \State Select its interval among consecutive lengths $A_{ij}w(B\cup\{j\})$ for $j\notin B$
 \State Record the corresponding $j$ for donor $i$ and set $B\gets B\cup\{j\}$
\EndFor
\State \Return the recorded permutation
\end{algorithmic}
\end{minipage}
\end{center}

The recurrence follows by partitioning the completions according to
the recipient of the next gift. In particular, the probability of
choosing an eligible $j\notin B$ is $w(B\cup\{j\})/w(B)$. Multiplying
along any feasible assignment, the intermediate counts cancel, leaving
$1/w(\varnothing)$. We require at most $O(n2^n)$ arithmetic operations
and $O(2^n)$ integers, each bounded by $n!$. Our implementation uses
memoisation to evaluate only the states reached.

\subsection{Alternative randomisation procedures}

We might try shuffling each donor's choices and stopping at the first
complete assignment found by backtracking. This gives equal probability
to each next choice that permits a completion, however many completions
it admits. In Example~\ref{ex:irreg}, participant 1 draws 2 or 3 with
probability $1/2$ each. Choosing 2 leaves two equally likely completions,
$2143$ and $2341$. Choosing 3 forces $3421$. The three assignment
probabilities are therefore $1/4,1/4,1/2$.
Optimising independent random scores also gives no uniformity guarantee.

In the switch chain we stay put with probability $1/2$. Otherwise
we choose an unordered donor pair uniformly and swap recipients if both
new pairs are eligible. We stay put if the swap fails. Each move between
distinct assignments and its reverse have probability $1/(2\binom n2)$,
giving detailed balance for $U$. Holding ensures aperiodicity. By
finite-state Markov chain convergence we approach $U$ from every start
if the switch graph is connected. With three people the two derangements
are isolated, so the starting assignment never changes. See
\citet{dyer} for graph-specific results.

\subsection{Implementing prescribed marginal probabilities}

If instead we specify $P$ in advance, Lemma~\ref{lem:birk} gives a
particularly simple procedure for a single year. We choose a term in
the decomposition with probability equal to its coefficient. For a
schedule we solve~\eqref{eq:lp}, choose a branch and apply
Lemma~\ref{lem:round}. In either case many feasible assignments may
have probability zero. Recall that on the ring the three cyclic shifts
already suffice even though ten other assignments are possible.

\section{Computational experiments}\label{sec:data}

In one synthetic example, twelve people in six households exchange
gifts over nine years. With an annual floor of $1/11$, insisting on
the smallest possible repeat probability raises the minimum expected
count from $3.273$ to $5.091$. In Section~\ref{sec:conflict} we examine
how often this happens and why the household sizes matter.

We first compare the two linear programmes (LPs) and the sampling
procedures on small exchanges. We then vary the eligibility rules and
the number of years. All instances are synthetic. We compare unrounded
objective values using an absolute tolerance of $10^{-7}$.
Appendix~\ref{app:computing} gives the computing environment and further
results. Appendix~\ref{app:preferences} considers preference scores.

\subsection{Exhaustive checks}

Theorem~\ref{thm:risk} allows us to check our implementation of the
compact formulation by solving the same problem in a much more direct
way. For small instances we can list all multisets of $T$ feasible
assignments. For each multiset we compute the average assignment
matrix, count the repeats and record whether this count is positive.
These quantities give the coefficients of one variable in the natural
formulation. The two LPs were constructed independently.

We enumerated all $2^2+2^6+2^{12}=4\,164$ loop-free labelled graphs
on two to four vertices. Of the $1\,447$ feasible graphs, $1\,308$
contained an unsupported edge and 147 had a disconnected switch graph.
After checking the subset counts and the support algorithm by direct
enumeration, we identified graphs having the same supported pairs.
This left 139 distinct feasible supports. For each we checked the
horizon formula, the single-year decomposition and the feasibility
test excluding reciprocal gifts.

For each support at $T=2,3$ we fixed
$P=P^U$ and compared expected counts at minimum risk, halfway from
that risk to one, and at one. For a second comparison, we listed the $m$ assignments in
lexicographic order, starting at rank one. Giving assignment $\ell$
probability $2\ell/[m(m+1)]$ favours those later in the list.
We again compared minimum risk and the expected count at that risk.
For these weighted matrices the optimal repeat-free mass satisfied all
cuts in Corollary~\ref{cor:risk}. Increasing the mass by $10^{-6}$
violated a cut whenever the minimum risk exceeded $10^{-6}$.

For $B_2,B_3$ we checked Theorem~\ref{thm:family} against the schedule
LP at floors $0,f_1/2,f_1$ and nine equally spaced budgets per floor from
minimum risk to one. The reverse block can always avoid repeats.
For $k=2,\ldots,10$ the compact LP agreed with the formula at $f_1$
over 41 budgets per size.

All comparisons in Table~\ref{tab:audit} agreed to within $10^{-7}$.
For example, in the 834 comparisons of expected repeat counts at
$P^U$, the largest absolute difference was below $10^{-15}$.
These checks test the implementations on finite instances. The proofs
establish why the formulations agree in general.

\begin{table}[!htbp]\centering\small
\caption{Exhaustive checks on small instances. The schedule LP counts uses in whole
schedules. We constructed the two LPs separately and solved both with HiGHS.}\label{tab:audit}
\begin{tabular}{@{}llrr@{}}\toprule
Quantity & Reference & Cases & \shortstack[r]{Maximum absolute\\discrepancy}\\\midrule
Assignment count & Permutations & 4164 & 0 \\
Maximum horizon & All cuts & 139 & 0 \\
Repeat-free floor & All cuts & 223 & $5.55\times10^{-17}$ \\
Repeat-free floor & Schedule LP & 223 & $5.55\times10^{-17}$ \\
Deterministic minimum & Schedule LP & 278 & 0 \\
Minimum risk at $P^U$ & Schedule LP & 278 & $2.22\times10^{-16}$ \\
Count at $P^U$, three budgets & Schedule LP & 834 & $8.88\times10^{-16}$ \\
Minimum risk, weighted $P$ & Schedule LP & 278 & $6.66\times10^{-16}$ \\
Count at minimum risk, weighted $P$ & Schedule LP & 278 & $1.33\times10^{-15}$ \\
Family frontier & Formula vs schedule LP & 54 & $4.44\times10^{-16}$ \\
 
\bottomrule\end{tabular}\end{table}

\FloatBarrier
\subsection{Formulation size and solution time}

The difference between the numbers of variables in
Table~\ref{tab:variables} is considerable. To investigate whether this
translates into a comparable reduction in solution time, we first
consider five instances for which both formulations can be solved.

We use $B_2$ and $B_3$ for the forward blocks of
Section~\ref{sec:family}, Block for the full six-person exchange,
Ring for Example~\ref{ex:ring} and Dense for five people with only
self-gifts excluded. For each instance let $r_*$ denote the smallest
attainable repeat probability at the specified floor. We report the
median time in milliseconds over five calls following one warm-up call.

\begin{table}[!htbp]\centering\small
\caption{Compact and enumerated LPs for three years. Counts are scalar
variables. Times include model construction and give the median of five
expected-count optimisations.}
\label{tab:comparison}
\begin{tabular}{@{}lrrrr@{}}\toprule
&\multicolumn{2}{c}{Variables}&\multicolumn{2}{c}{Total time (ms)}\\
\cmidrule(lr){2-3}\cmidrule(lr){4-5}
Graph & Compact & Enumerated & Compact & Enumerated\\\midrule
$B_2$ & 22 & 10 & 1.47 & 0.56 \\
Block & 40 & 56 & 1.51 & 1.34 \\
Ring & 46 & 455 & 1.47 & 2.85 \\
$B_3$ & 58 & 3276 & 1.65 & 18.37 \\
Dense & 61 & 15180 & 1.60 & 95.92 \\
 
\bottomrule\end{tabular}\end{table}

As in Section~\ref{sec:natural}, we used one variable per multiset.
Both timings exclude the preliminary solve for $r_*$. For the enumerated
model we timed multiset generation and optimisation together, excluding
the initial enumeration of single-year assignments. At $T=2,3$, floor $f_1$
and budget $(1+r_*)/2$, both models agreed on all ten instances.

Why is the smaller group more expensive to enumerate? Although Block
has one more participant than Dense, it admits only six assignments
per year compared with 44 for Dense. At $T=3$ this gives just 56
multisets for Block (Table~\ref{tab:comparison}). On Dense the compact
LP took $1.60$ ms against $95.92$ ms for enumeration. On Block
enumeration was slightly faster, as it was for $B_2$.

\begin{figure}[!htbp]\centering
\includegraphics[width=.99\linewidth]{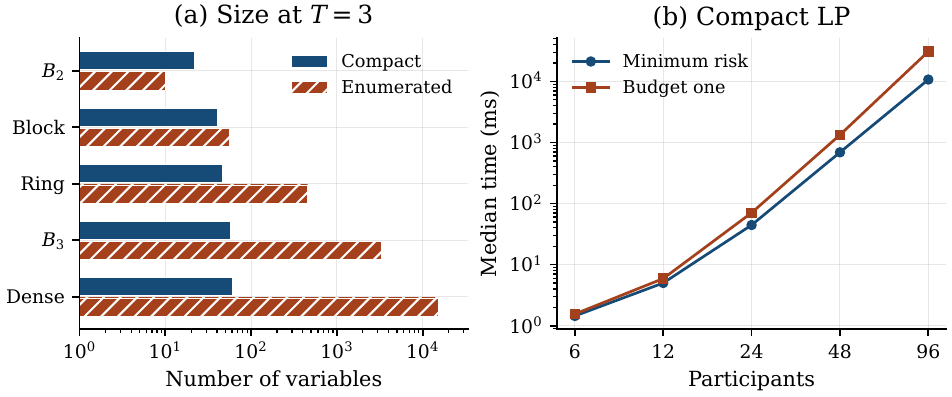}
\caption{(a) Number of variables at $T=3$ for the two formulations.
(b) Median total times on Mixed for the two budgets in Table~\ref{tab:time}.
The horizontal axis in (a) and both axes in (b) are logarithmic.}
\label{fig:performance}
\end{figure}

For the larger problems we used groups with household sizes $1,2,3$
repeated in that order, excluding gifts within a household (Mixed).
Figure~\ref{fig:performance} compares median times at $r=r_*$ and $r=1$. They include support detection, model construction and
optimisation, excluding the preliminary calculation of $r_*$ and
schedule recovery. Appendix~\ref{app:families} gives model dimensions
and the breakdown of times.

At $n=96$ median total times were 10.7 and 30.9 seconds respectively (Table~\ref{tab:time}). To vary the horizon and floor separately we also tested $T=\lceil K/2\rceil$ at $f_1$ and $T=K$ at $f_1/2$ up to $n=48$, recomputing the minimum budget. At $n=48$ the tight-budget times were 22 and 24 ms respectively, compared with 690 ms at the original setting. Both changes allowed zero risk. These timings describe specific inputs and solver behaviour.

For a given set of supported pairs, changing $T$ leaves the numbers of
variables and constraints unchanged. The running time can still depend on $T$.

\subsection{Sampling distributions and mixing}

Consider the last row of Table~\ref{tab:sample}. On the five-person
ring the matching decomposition omits ten of the thirteen assignments,
yet gives each donor precisely the required chance of drawing each
name. How well does each method approximate the uniform distribution
on assignments, and how close are its pair probabilities to the
specified targets?

In addition to Block, Dense and Ring, we used Triangle (all off-diagonal
pairs on three people) and Irregular (Example~\ref{ex:irreg}). For each
method and graph we checked every assignment in ten seeded runs of
$2\,000$ assignments. We started the chains at successive lexicographic
states, returning to the first as necessary, and retained every step
without burn-in. Let $\widehat\pi$ be the empirical distribution
of assignments and $\widehat P$ its marginal matrix. For a target matrix
$P$ we report the maximum absolute marginal error alongside the total
variation distance to the uniform distribution $U$ on assignments,
\[
\operatorname{err}(\widehat P,P)=\max_{e\in S}|\widehat p_e-p_e|,
\qquad
\mathrm{TV}(\widehat\pi,U)=\tfrac12\sum_X|\widehat\pi_X-U_X|.
\]
Total variation distance is zero when the distributions agree and
one when they give positive probability to disjoint sets of outcomes.

\begin{table}[!htbp]
\centering\small
\caption{Ring, mean (sample standard deviation) over ten runs.
$P^*=[s_{ij}/3]$. The two error columns refer to distinct targets.}
\label{tab:sample}
\begin{tabular}{@{}lccc@{}}\toprule
Method & TV to $U$ & Error to $P^U$ & Error to $P^*$\\\midrule
Completion counts & 0.031 (0.008) & 0.020 (0.009) & 0.065 (0.012) \\
Rejection & 0.031 (0.006) & 0.021 (0.007) & 0.060 (0.009) \\
Backtracking & 0.187 (0.012) & 0.164 (0.009) & 0.115 (0.008) \\
Random scores & 0.053 (0.010) & 0.040 (0.010) & 0.033 (0.008) \\
Lazy swaps & 0.288 (0.225) & 0.204 (0.178) & 0.243 (0.157) \\
Decomposition & 0.769 (0.000) & 0.062 (0.007) & 0.012 (0.009) \\
 
\bottomrule\end{tabular}
\end{table}

The decomposition used in the experiment gives each of three
assignments probability $1/3$. These differ from the three cyclic
shifts of Example~\ref{ex:ring}. Under $U$ the ten omitted assignments have total probability
$10/13$, which accounts for the entire TV distance. Since each donor
draws each possible recipient in exactly one of the three assignments, the
true marginal matrix is $P^*$. Thus the method with the largest TV
distance also has the smallest observed error relative to $P^*$.
The remaining error in $\widehat P$ is due to sampling.

Increasing the sample size cannot resolve a different difficulty with
the switch chain. Two cyclic shifts on Ring are isolated. Starting at
either of these assignments gives TV distance $12/13$ at every step.
Appendix~\ref{app:streams} gives results for different sample sizes,
rejection probabilities and transition matrices.

\subsection{Independent draws and repeat-free floors}

We return to the six friends, now exchanging gifts over five
Christmases. This time we exclude only self-gifts. We can retain
the full single-year floor of $1/5$ without a repeat by seating the
friends in a circle and using each of the five non-zero cyclic
shifts once, in a uniformly random order. How many repeats would we
expect if we organised the draws independently?

By~\eqref{eq:ind}, the 30 possible pairs contribute a total of
$30(4/5)^5=9.8304$ expected repeats. We simulated ten batches of
$2\,000$ five-year schedules using independent uniform assignments
obtained by completion counts. The mean was $9.828$ repeats (sample
standard deviation of the batch means $0.023$). Randomly ordering the
five cyclic shifts gave zero repeats in every schedule. The two
procedures agree on annual pair probabilities, although their
distributions over complete assignments differ.

To examine how often we can retain the full floor under additional
restrictions, we compared nine families at $n=6,12,24,48,96$. They include
household exclusions, regular graphs, independent eligibility restrictions
and a historical rule (History2) excluding the assignments from two
earlier years. Appendix~\ref{app:families} gives the constructions and
results by family.

By the midpoint, 4 of the 156 feasible graphs had lost some of the
floor. By the last repeat-free year, 85 had (Table~\ref{tab:fixed}).
In two cases some supported pair became impossible. As predicted
in Section~5.3, regular graphs retained their full floor because their
edges decompose into disjoint perfect matchings. The proportions
describe this mix of families and have no population interpretation.

\begin{figure}[!htbp]\centering
\includegraphics[width=.75\linewidth]{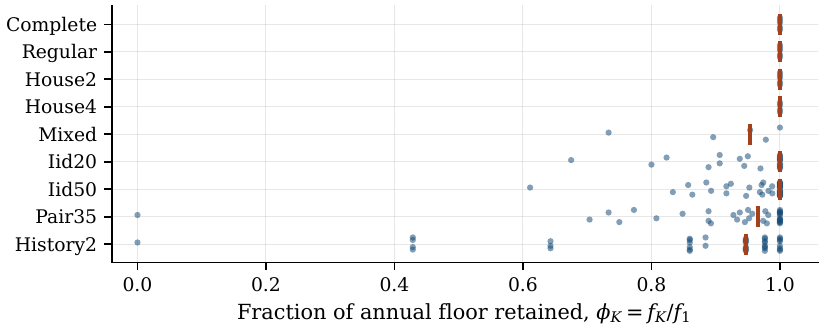}
\caption{Fraction of the annual floor retained at $T=K$. Each point
is a feasible graph, offset vertically to reduce overlap. Vertical
marks give family medians. The two instances with a zero floor
belong to Pair35 and History2, one in each family.}\label{fig:fairness}
\end{figure}

To measure the size of the loss, define $\phi_T=f_T/f_1$.
Figure~\ref{fig:fairness} gives the distribution at $T=K$.
For example, when each directed pair was retained independently with
probability $1/2$ (Iid50), the median was one, yet the smallest value was
$0.611$. In History2 the median was $0.947$ and one graph lost the
floor entirely.

We also compared absolute and relative floors on all 82 feasible graphs
with $n\le24$. We maximised the relative floor first without and then
with the additional requirement $p_e\ge f_1$. This allows the best
possible tie-breaking among absolute optima. On 57 graphs the second value was smaller by more than $10^{-7}$.
We return to one of these graphs in Section~\ref{sec:relative}.

\FloatBarrier
\subsection{Repeat probability and expected count}\label{sec:conflict}

How often did choosing the smallest possible risk increase the
expected number of repeats? For each of the 82 feasible graphs with
$n\le24$ we set $T=K$ and required the single-year floor $f_1$.
We compared the minimum expected count at the smallest feasible risk
budget with the minimum at budget one.

On 42 graphs the floor forced a positive probability of a repeat.
Of these, 20 had a higher expected count at minimum risk. We used
$10^{-7}$ as the threshold for both comparisons. This occurred on all 16 History2 graphs
among the 42 and on four of the other 26. The proportion therefore
depends on the mix of families in this experiment.

\paragraph{Twelve people in six households.}
The Mixed instance has two households of each size one, two and three.
Over $K=9$ years at $f_1=1/11$, insisting on the smallest repeat
probability raises the expected count by more than half.
\begin{center}\small
\begin{tabular}{@{}rrrr@{}}\toprule
Minimum risk & Count at minimum risk & Unrestricted count & Increase\\\midrule
0.1818 & 5.091 & 3.273 & 55.6\% \\
 
\bottomrule\end{tabular}
\end{center}
We can account for the minimum repeat probability directly. Consider
a donor from a household of three and a recipient who lives alone.
The recipient has eleven possible donors, each of whom must therefore
give to this recipient with probability $1/11$. On the other hand,
our chosen donor has only nine possible recipients and must give to
each of them in any repeat-free schedule. Hence the probability of a
repeat-free schedule is at most the expected number of gifts from
this donor to this recipient, namely $9/11$. This gives the lower
bound $2/11$ attained above.

\subsection{Joint and sequential planning}

Finally, suppose we drop the marginal probability requirement and
simply wish to minimise the number of repeats. We could solve
\eqref{eq:mip} for all years together or minimise the number of repeats
one year at a time. In the latter case we break ties by maximising
the sum of independent uniform $[0,1)$ pair scores scaled by $1/(2n)$.
Their total is less than one, so they cannot compensate for a single
extra repeat.

In 184 of the 192 comparable cases the two approaches gave the same
number of repeats. In each of the remaining eight, three of which used
the six-person construction, joint optimisation saved one repeat.
Thus, although choosing $\slotC$ first in Table~\ref{tab:names} shows
how an early choice can preclude a repeat-free solution, the advantage
of planning jointly was small on the instances considered.
Appendix~\ref{app:plans} gives the results by family and a second
sequential comparison.

\FloatBarrier

\FloatBarrier
\section{Discussion}

\subsection{Interpretation of repeat risk}

Suppose we are told that at least one of the six friends in
Section~1 has drawn the same name twice. If the first procedure in
Table~\ref{tab:choices} was used, we can immediately say who has done
so. Alice, Ben and Cara must all have repeated their assignments.
If the second procedure was used, we know that precisely one of Alice
and Ben has drawn the same name twice.

We may therefore also be interested in the expected number of repeats
\emph{given} that at least one occurs. Writing $R=R(N)$ and assuming
$\Prb(R>0)>0$, we have
\[
             \E[R\mid R>0]=\frac{\E R}{\Prb(R>0)}.
\]
For the two procedures we obtain three and one, respectively. Thus,
although the first procedure avoids repeats altogether with probability
$2/3$, when a repeat does occur it is accompanied by two others.

\subsection{Distribution of repeats among participants}
There is a further distinction to be made between the number of repeats
and the number of participants who experience them. For example, a
participant drawing the same name three Christmases in succession
accounts for two repeats. Let $R_i=\sum_j(N_{ij}-1)_+$ be the number
of repeats for donor $i$. The number of donors affected is then
$A_{\rm aff}=\sum_i\1_{\{R_i>0\}}\le R$.

Let $r_i=\Prb(R_i>0)$ be donor $i$'s probability of experiencing a
repeat. A repeat somewhere in the group is the union of these events,
so the largest individual probability and the union bound give
\[
  \max_i r_i \le \Prb(R>0)\le \sum_i r_i=\E A_{\rm aff}\le \E R.
\]
For $T=2$ the last inequality is an equality. In Table~\ref{tab:choices}
the first procedure attains the lower bound on group risk because the
three donors repeat together. The second attains the union bound because
Alice and Ben repeat on disjoint events. Cara's probability falls to zero
even as the group probability rises.

\subsection{Absolute and relative marginal fairness}\label{sec:relative}
Consider the six-person Iid50 instance with seed 377061 in Section~9.4.
We can give each donor at least two thirds of their equal share
$1/d_i$ for every supported recipient. Suppose instead that we insist
on the largest absolute floor, $1/4$. Even if we choose the best
relative floor among all matrices attaining $1/4$, we can now guarantee
only half of each donor's equal share. Thus an organiser who wants to
protect a donor with very few choices may prefer the relative floor.

Neither criterion takes account of how much a participant would like
to draw a particular name. In particular, assigning a very low score
to a supported pair still leaves it with positive probability whenever
the floor is positive. If the pair is to be excluded, we must specify
this in the eligibility matrix.

\subsection{Unconditional guarantees and limitations of the model}
\begin{samepage}
Before either draw takes place, Cara has probability $1/3$ of drawing
Dan in the second year under either procedure. What if we learn that
she drew him in the first year? Under the first procedure her probability
of drawing him again is now one. Under the second it is zero. The annual
guarantees apply \emph{before} the schedule is sampled, with the
participants and eligibility fixed.
\par\end{samepage}

In practice the organiser must also decide how to communicate the
assignments and how to deal with withdrawals. Equal marginal probabilities
do not guarantee secrecy. On the five-person ring anyone who knows
that a common cyclic shift was used can deduce all the assignments
from their own.

\section{Conclusion}

The two procedures for our six friends agree on the probability of
every complete assignment in each year. Under the first procedure
Alice, Ben and Cara repeat together. Under the second, at most one
of them repeats. Choosing the first procedure halves the probability
of any repeat but raises the expected number of repeats from $2/3$
to one.

Suppose the participants and eligibility remain fixed and we want
the same feasible matrix of pair probabilities each year. We can
avoid repeats over $T$ years exactly when every entry is at most
$1/T$ (Corollary~\ref{cor:cost}). If we allow repeats, we can minimise their expected number
subject to a bound on the probability that anyone repeats.

The natural formulation tells us the probability of every schedule.
To run the exchange we need only a way to generate one. The compact
linear programme determines how often to insist on avoiding repeats
and how much each branch contributes to the annual pair probabilities. We can then
construct the schedule by rounding and matching.

This argument uses our freedom to reorder the years. Prescribing
different probabilities for different years can invalidate the
entrywise test. If eligibility itself varies, deciding whether a
repeat-free schedule exists is NP-complete even for two years.

What guarantees could we offer if a participant withdrew, or once
the first year's draws were known? We might also ask how to limit
each participant's own chance of a repeat.

For the six friends, the distinction is simple. Both procedures
give Cara exactly the same chance of drawing each name this Christmas.
Only one ensures that she will draw a different name next Christmas.

\begin{samepage}
\paragraph{Code and data availability.}
The Lean formalisation (version~1.0.0) and the verification script
described in Appendix~\ref{app:lean} are available from
\href{https://doi.org/10.5281/zenodo.25601307}{Zenodo}~\cite{santalean}.
The Python and AMPL models, synthetic instances, random seeds and
experimental results remain private.

\paragraph{Use of generative AI.}
OpenAI GPT-6.3 Astra assisted with formalisation in Lean and manuscript revision.
\end{samepage}

\clearpage
\appendix
\section{Supplementary arguments and preference experiment}

\subsection{Derangements without reciprocal gifts}\label{app:cycles}

We return to the count $D_n$ in Section~\ref{sec:fair}.1. If $j$ specified donors draw their own names, the remaining names
can be assigned in $(n-j)!$ ways. By inclusion--exclusion the number
of derangements is
\[
 D_n=\sum_{j=0}^n(-1)^j\binom nj(n-j)!
     = n!\sum_{j=0}^n\frac{(-1)^j}{j!}.
\]
Hence $D_n/n!\to e^{-1}$. How many derangements also avoid reciprocal gifts?

\begin{proposition}\label{prop:limit}
\leanmark Among uniformly chosen derangements of $n$ people, the probability
of no reciprocal gifts tends to $e^{-1/2}$ as $n\to\infty$.
\end{proposition}
\begin{proof}
We use inclusion--exclusion, this time marking reciprocal pairs in a
derangement. Since no two such pairs can share a participant, there are
$n!/(2^b b!(n-2b)!)$ ways to choose $b$ such pairs. The remaining participants
must form a derangement, giving $D_{n-2b}$ completions. Here we take
$D_0=1$, corresponding to the unique empty permutation. We allow
further, unmarked reciprocal gifts.

A derangement with $k$ reciprocal pairs has $\binom{k}{b}$ such markings.
Summing with signs $(-1)^b$ gives $(1-1)^k$, retaining precisely those
derangements with $k=0$. If there are $G_n$ of these, we obtain
\[
 \frac{G_n}{n!}=\sum_{0\le b\le n/2}
 \frac{(-1/2)^b}{b!}\frac{D_{n-2b}}{(n-2b)!}.
\]
For fixed $b$ the second factor tends to $e^{-1}$ and lies in $[0,1]$.
Extending the sum by zeros, we can pass to the limit term by term
since $\sum_b (1/2)^b/b!$ converges. Thus $G_n/n!\to e^{-1/2}e^{-1}$.
Dividing by $D_n/n!\to e^{-1}$ gives the result.
\end{proof}

\subsection{Maximum entropy on the five-person ring}\label{app:entropy}

\begin{lemma}[Relative entropy]\label{lem:relative}
\leanmark For finite probability vectors $p,q$ with $q_i>0$ whenever
$p_i>0$, we have $\sum_{i:p_i>0}p_i\log(p_i/q_i)\ge0$, with equality
exactly when $p=q$.
\end{lemma}
\begin{proof}
For $p_i>0$ apply $\log x\le x-1$ at $x=q_i/p_i$.
Each summand is at least $p_i-q_i$, with equality only at $p_i=q_i$.
For $p_i=0$ the contribution is zero, at least $-q_i$, with the same
equality condition. The lower bounds sum to zero.
\end{proof}

\begin{corollary}\label{cor:uniform}
\leanmark On a nonempty finite assignment set, $H(\pi)\le\log|\Omega(G)|$,
with equality only for the uniform distribution.
\end{corollary}
\begin{proof}
Set $q_X=1/|\Omega(G)|$ in Lemma~\ref{lem:relative}.
\end{proof}

\begin{corollary}\label{cor:rows}
\leanmark The entropy of the assignment is at most the sum of the entropies
of the individual donors' choices, $H(\pi)\le-\sum_{e\in S}p_e\log p_e$.
\end{corollary}
\begin{proof}
Extend $\pi$ by zero to all recipient lists $x$, including those with
duplicates. The product distribution $q_x=\prod_i p_{i,x_i}$ has total
mass one and is positive wherever $\pi_x>0$. Expanding $\log q_x$ there
and collecting the terms for each pair gives
$-\sum_x\pi_x\log q_x=-\sum_{e\in S}p_e\log p_e$. Apply Lemma~\ref{lem:relative}.
\end{proof}

The uniform draw in Example~\ref{ex:ring} favours the person two places
ahead. We give an assignment a factor $z$, with $0<z<1$, for each donor
making this choice. The weights sum to $Z(z)$. We choose $z$ to make
all three offsets equally likely.

\begin{proposition}[The fair ring]\label{prop:ring}
\leanmark Let $z$ be the unique positive root of $z^5+2z^3-z-1=0$.
On the ring of Example~\ref{ex:ring} the unique maximum-entropy
distribution at the optimal floor is $q_X=z^{s(X)}/Z(z)$.
Its entropy is $\log Z(z)-(5/3)\log z$.
\end{proposition}
\begin{proof}
Recall that $s(X)$ counts the donors choosing offset two. Weighting
each assignment by $z^{s(X)}$ and using rotational symmetry, the total
weight for which a given donor makes this choice is
$zZ'(z)/5=z+3z^3+z^5$. Reflection gives each other
offset half the remaining weight, $1+2z+z^3$. Equating these expressions
gives the polynomial above. It changes sign between zero and one.
For positive $z$ the equation becomes $z^4+2z^2=1+1/z$, whose two sides
are strictly increasing and strictly decreasing respectively. Hence the
root exists and is unique, and $q$ gives every supported pair probability $1/3$.

Every distribution $\pi$ attaining this floor has $\E_\pi s=5/3$.
Thus $-\E_\pi\log q_X=\log Z(z)-(5/3)\log z$, including when $\pi=q$.
Its difference from $H(\pi)$ is the relative entropy of $\pi$ with
respect to $q$. Lemma~\ref{lem:relative} proves both optimality and uniqueness.
\end{proof}
Numerically $\theta=\log z\simeq-0.12967$ and $H(q)\simeq2.5486$ nats.

\newpage
\subsection{Time-varying eligibility and Latin squares}\label{app:latin}

If we allow the number of years to form part of the input, there is
also a natural connection with the NP-complete problem of completing
a partial Latin square \cite{latin}. For a square of order $m$ take
two disjoint groups of $m$ participants and consider $m$ years. Let
the rows correspond to donors in the first group, the columns to years
and the symbols to recipients in the second group.
Allow every symbol at an empty cell and force the given symbol at a filled
cell. In the reverse direction, number both groups and the years modulo $m$.
In year $t$, donor $j$ in the second group gives to $j+t$ in the first.

\begin{proposition}\label{prop:latin}
\leanmark For $m\ge1$ the construction excludes self-gifts and admits a
repeat-free schedule if and only if the partial square has a completion.
\end{proposition}
\begin{proof}
Since each recipient receives exactly one gift in each year, every
symbol occurs once in each column. Since no donor draws the same name
twice, every symbol also occurs once in each row. Conversely, the
entries of a completed square specify the forward gifts. Each return
shift is a bijection and the $m$ shifts give each donor $m$ distinct
recipients. All gifts pass between disjoint groups.
\end{proof}
Constructing the $m$ eligibility matrices takes
$O(m^3)$ time, polynomial in the explicit square's size.

\subsection{The cost of a marginal guarantee}\label{app:preferences}

We now consider the effect of imposing a marginal probability floor
when participants attach different scores to the names they might draw.
For this comparison we use the same twelve-person Mixed graph
(Table~\ref{tab:families}) and compare two models, \emph{independent
scores} and \emph{group affinities}.

For the first model we generated twelve matrices of independent
uniform $[0,1)$ scores $\varepsilon_{ij}$. For the second we
assigned each person to group $g(i)=(i-1)\bmod 3$ and drew a $3\times3$
matrix $B$ of independent uniform affinities per instance. We used
$u_{ij}=0.7B_{g(i),g(j)}+0.3\varepsilon_{ij}$.
It is important here that the affinity depends on \emph{both} groups.
Adding a bonus depending only on the recipient would leave the ranking
of all assignments unchanged, as the following observation shows.

\begin{lemma}\label{lem:bonus}
\leanmark If $\sum_i p_{ij}=1$ for every $j$, then
$\sum_{ij}p_{ij}(u_{ij}+v_j)=\sum_{ij}p_{ij}u_{ij}+\sum_jv_j$.
\end{lemma}
\begin{proof}
Collecting the bonus terms for recipient $j$ gives $v_j\sum_i p_{ij}=v_j$.
\end{proof}

\begin{figure}[htbp]
\centering
\includegraphics[width=.98\linewidth]{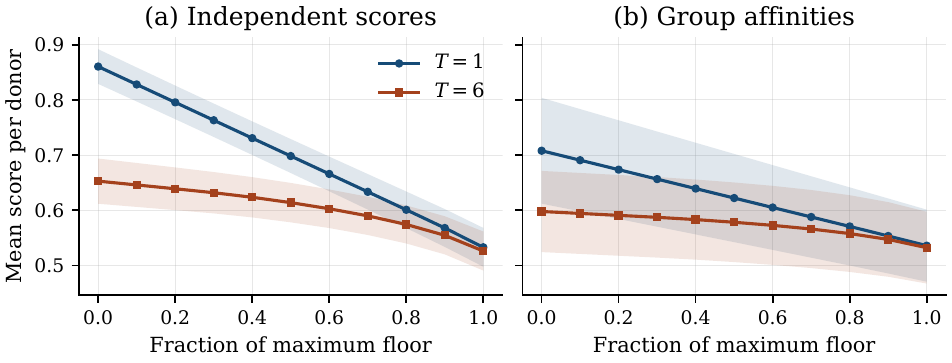}
\caption{Optimised score per donor. The horizontal coordinate is the
fraction of the maximum floor $f_T$ for the indicated horizon.
Shading shows one sample standard deviation either side of the mean over
twelve score realisations. The same marginal constraints apply to each
panel.}
\label{fig:utility}
\end{figure}

At eleven equally spaced fractions of $f_T$ we maximised annual score
per donor on the repeat-free polytope. At $T=1$ the mean fell from
$0.860$ to $0.533$ for independent scores and from $0.708$ to $0.536$
for affinities (Figure~\ref{fig:utility}). Scoring the independent-score
optimisers under the affinity criterion instead gave $0.637$ at zero
floor. Thus the new scores changed the preferred assignments. The two
scales describe synthetic preferences and carry no welfare interpretation.

\clearpage
\section{Formal proofs in Lean}\label{app:lean}

Table~\ref{tab:proofs} identifies the 18 mathematical statements
marked with a shield. Lean~4.36.0 checked their formal counterparts.
The audit checks the axiom dependencies of 27 declarations, including
supporting results. Proposition~\ref{prop:reduction} covers the
reduction. The complexity argument in Corollary~\ref{cor:hard} and the
computational experiments lie outside these checks.

The formal and written proofs may take different routes.
For example, to establish Lemma~\ref{lem:round}, we split each expected
count into units, of which at most one is fractional. We then apply
matching decomposition to an enlarged graph. A random cyclic shift
makes every year equally likely for each assignment.

To check the proofs, download \texttt{secret-santa-lean-1.0.0.zip}
from \href{https://doi.org/10.5281/zenodo.25601307}{Zenodo}~\cite{santalean}
and extract the archive. In the project directory, run
\mbox{\texttt{lake exe cache get}} followed by
\mbox{\texttt{lake env python3 check.py}}. The files in
Table~\ref{tab:proofs} are in the \texttt{Santa/} subdirectory.
The declarations belong to the namespace \texttt{Santa} or one of its
subnamespaces. Each result number links back to its statement.

\begin{table}[!ht]
\centering\small
\caption{Correspondence between the results and their Lean declarations.}
\label{tab:proofs}
\begin{tabular}{@{}lll@{}}
\toprule
Result & Source file & Declaration\\
\midrule
Lemma~\ref{lem:birk} & \texttt{Basic.lean} & \texttt{supported\_birkhoff}\\
Lemma~\ref{lem:round} & \texttt{Rounding.lean} & \texttt{balanced\_implementation}\\
Corollary~\ref{cor:cost} & \texttt{Rounding.lean} & \texttt{optimal\_count}\\
Proposition~\ref{prop:cut} & \texttt{Horizon.lean} & \texttt{cut\_characterisation}\\
Theorem~\ref{thm:risk} & \texttt{Risk.lean} & \texttt{compact\_risk}\\
Corollary~\ref{cor:risk} & \texttt{Prescribed.lean} & \texttt{prescribed}\\
Proposition~\ref{prop:block} & \texttt{Floor.lean} & \texttt{family\_floor}\\
Theorem~\ref{thm:family} & \texttt{Frontier.lean} & \texttt{family\_frontier}\\
Proposition~\ref{prop:coupling} & \texttt{Obstructions.lean} & \texttt{incompatible}\\
Proposition~\ref{prop:fractional} & \texttt{Obstructions.lean} & \texttt{fractional}\\
Proposition~\ref{prop:reduction} & \texttt{Reduction.lean} & \texttt{two\_year\_reduction}\\
\midrule
Proposition~\ref{prop:limit} & \texttt{Limit.lean} & \texttt{no\_reciprocals}\\
Lemma~\ref{lem:relative} & \texttt{Entropy.lean} & \texttt{relative}\\
Corollary~\ref{cor:uniform} & \texttt{Entropy.lean} & \texttt{uniform}\\
Corollary~\ref{cor:rows} & \texttt{Entropy.lean} & \texttt{row\_bound}\\
Proposition~\ref{prop:ring} & \texttt{Ring.lean} & \texttt{ring\_maximum}\\
Proposition~\ref{prop:latin} & \texttt{Latin.lean} & \texttt{latin\_reduction}\\
Lemma~\ref{lem:bonus} & \texttt{Latin.lean} & \texttt{recipient\_bonus}\\
\bottomrule
\end{tabular}
\end{table}

For Proposition~\ref{prop:limit}, \texttt{Pairs.lean} counts markings
by deleting a distinguished reciprocal pair. For Proposition~\ref{prop:ring},
\texttt{catalogue} checks all eligible offsets, \texttt{partition}
checks the polynomial and \texttt{root} proves existence and uniqueness.
The numerical approximations and the preference experiment are separate
from these proofs.

In the main scheduling results we use a finite sample space with
positive real weights summing to one. In Theorem~\ref{thm:risk} the two formulations
admit exactly the same upper bounds on repeat probability and expected
repeat count. This also covers infeasible budgets. In
Theorem~\ref{thm:family} the formal parameter is $k-1$ and the return
graph may be any $k$-regular bipartite graph.

For Propositions~\ref{prop:reduction} and~\ref{prop:latin}, Lean checks
that each construction excludes self-gifts and preserves feasibility
in both directions. The running times, membership in NP and cited
hardness results are treated separately in the text. The checks do
not certify the translation from prose, the experimental software or
the implementation costs discussed in Appendix~\ref{app:computing}.

\clearpage
\section{Implementation and supplementary experiments}\label{app:computing}

\paragraph{Cost of Algorithm~1.}
With $s=|S|$, a sparse implementation scans at most $s$ supported
entries per step. Finding an alternating cycle by depth-first search
and updating its entries therefore take $O(s^2)$ operations over all
rounding steps, followed by $T$ matching calls. The Python implementation
scans a dense array, so its scans can take $O(sn^2)$ operations in total.
For rational inputs the least common denominator divides the product
of the input denominators. Its bit length is polynomial in the input
length and no update needs a finer grid. Each branch probability can
therefore be sampled by an exact bounded integer draw, with expected
polynomial bit cost per step using rejection of out-of-range bit strings.
The numerical experiments use floating point. Explicit output requires
$nT$ recipient labels even when $T$ is supplied in binary.

\paragraph{Reference environment.}
All the graphs are synthetic. The reference run used an Apple M4 with
10 CPU cores and 16\,GB memory, macOS 27.3 on arm64, Python 3.13.9,
NumPy 2.1.3, SciPy 1.15.3 with HiGHS 1.8.0, and NetworkX 3.4.2.
We used the HiGHS interface for linear and mixed-integer optimisation
(see \cite{highs} for simplex background). The reported execution
times describe performance on this hardware and these instances.
Solver optimality is understood within numerical tolerances. Small-instance
checks use integer counts and compare LP values to absolute tolerance
$10^{-7}$. Raw records include seeds, graph matrices, solutions, assignment
histograms and transition matrices. Every reported maximum discrepancy
uses unrounded objective values.

\subsection{Benchmarks and formulation sizes}\label{app:families}

Table~\ref{tab:families} defines the remaining test instances.
\begin{table}[!htbp]\centering\small
\caption{Synthetic families. All exclude self-gifts. The two history
designs differ in the number of previous assignments removed.}
\label{tab:families}
\begin{tabular}{@{}lp{.72\linewidth}@{}}\toprule
Family & Construction\\\midrule
Complete, Regular & All off-diagonal pairs, or cyclic offsets $1,\ldots,\lfloor n/3\rfloor$.\\
House2, House4 & Consecutive households of two or four, truncating the last. Exclude gifts within households.\\
Mixed & Repeat household sizes $1,2,3$ with the same exclusion.\\
Iid20, Iid50 & Retain directed pairs independently with probability $0.20$ or $0.50$.\\
Pair35 & For each unordered pair independently, keep both directions with probability $0.35$ and otherwise neither.\\
History2, History1 & Remove two assignments or one from Mixed, respectively. Each maximises the sum of independent uniform $[0,1)$ scores. For History2, remove the first assignment and draw fresh scores from the same seeded stream for the second.\\
Changing, No2 & Retain each Mixed pair independently each year with probability $0.77$. No2 also bans reciprocal gifts.\\
Bottleneck & Six-person construction of Example~\ref{ex:six}.\\\bottomrule
\end{tabular}
\end{table}

For $n\in\{6,12,24,48,96\}$ we generated the first five families
of Table~\ref{tab:fixed} once per size and the other four with eight
seeds per size.
We included infeasible instances in the totals for each family.

\begin{table}[!htbp]
\centering\small
\caption{Fixed graphs. Unsupported counts feasible graphs with at least
one such edge. Drops compare $f_{\lceil K/2\rceil}$ and $f_K$ with $f_1$
using tolerance $10^{-8}$. Zero refers to $f_K$.}
\label{tab:fixed}
\begin{tabular}{@{}lrrrrrr@{}}\toprule
Family & Total & Feasible & Unsupported & Mid drop & Final drop & Zero\\\midrule
Complete & 5 & 5 & 0 & 0 & 0 & 0 \\
Regular & 5 & 5 & 0 & 0 & 0 & 0 \\
House2 & 5 & 5 & 0 & 0 & 0 & 0 \\
House4 & 5 & 4 & 0 & 0 & 0 & 0 \\
Mixed & 5 & 5 & 1 & 0 & 4 & 0 \\
Iid20 & 40 & 21 & 4 & 1 & 10 & 0 \\
Iid50 & 40 & 37 & 6 & 0 & 18 & 0 \\
Pair35 & 40 & 34 & 8 & 3 & 21 & 1 \\
History2 & 40 & 40 & 8 & 0 & 32 & 1 \\
All & 185 & 156 & 27 & 4 & 85 & 2 \\
 
\bottomrule\end{tabular}
\end{table}

For the timing comparison on Mixed, $r_*$ denotes minimum risk.
For the expected-count objective of~\eqref{eq:lp}, total time includes
support detection, array construction and optimisation. It excludes
data generation, the preliminary solve for $r_*$ and schedule recovery.
Solver time measures the SciPy \texttt{linprog} call including its interface.
\begin{table}[!htbp]\centering\small
\caption{Compact formulation at $T=K$, floor $f_1$. Columns under
$r_*$ give solver and total times. The last column gives total time at
$r=1$. Dimensions exclude variable bounds and precede presolve.}
\label{tab:time}
\setlength{\tabcolsep}{4.5pt}
\begin{tabular}{@{}rrrrrrrrrr@{}}\toprule
 & & & & & & &\multicolumn{2}{c}{$r_*$ (ms)}& $r=1$ (ms)\\
\cmidrule(lr){8-9}
$n$ & $|S|$ & $T$ & Variables & Rows & $f_1$ & $r_*$ & Solver & Total & Total\\\midrule
6 & 18 & 3 & 55 & 78 & 0.3333 & 0.0000 & 0.71 & 1.44 & 1.55 \\
12 & 116 & 9 & 349 & 396 & 0.0909 & 0.1818 & 4.20 & 5.01 & 5.91 \\
24 & 520 & 21 & 1561 & 1656 & 0.0435 & 0.0870 & 43.58 & 44.50 & 70.65 \\
48 & 2192 & 45 & 6577 & 6768 & 0.0213 & 0.0426 & 687 & 690 & 1333 \\
96 & 8992 & 93 & 26977 & 27360 & 0.0105 & 0.0211 & 10728 & 10731 & 30897 \\
 
\bottomrule\end{tabular}
\end{table}

\FloatBarrier
\subsection{Sampling variation and the switch chain}\label{app:streams}

For each method we took ten fresh streams on Ring and computed the
empirical distribution after the first $200$, $2\,000$ and $20\,000$
assignments of each stream. Table~\ref{tab:streams} gives the means.
Increasing the sample size reduces the observed error for several
methods, but this alone does not establish convergence to $U$.

\begin{table}[!htbp]\centering\small
\caption{Mean total variation distance to $U$ over ten streams on
Ring, by number of draws. Table~\ref{tab:chain} instead considers the
worst starting state of the switch chain.}\label{tab:streams}
\begin{tabular}{@{}lrrr@{}}\toprule
Method & $200$ & $2\,000$ & $20\,000$\\\midrule
Completion counts & 0.093 & 0.028 & 0.009 \\
Shuffled backtracking & 0.210 & 0.188 & 0.185 \\
Random edge scores & 0.106 & 0.048 & 0.042 \\
Lazy swaps & 0.506 & 0.305 & 0.235 \\
Matching decomposition & 0.769 & 0.769 & 0.769 \\
 
\bottomrule\end{tabular}
\end{table}

For Ring, a uniformly generated permutation is rejected with probability
$107/120$. In the five small examples we discarded rejected permutations
and tried again. No draw reached the limit of $100\,000$ proposals,
which would have stopped the run. For the Pair35 family we considered each unordered pair independently,
keeping both directions with probability $0.35$ and neither otherwise.
The twelve-person instance with seed 383075 has just nine feasible
assignments. We did not
run rejection sampling on it. Exact counting gives $12!/9=53\,222\,400$
expected proposals per success without a limit.

\begin{table}[!hb]
\centering\small
\caption{Lazy swap chain. Worst total variation distance to the global
uniform distribution after $h$ steps, calculated from powers of the transition
matrix. Components refer to the switch graph.}
\label{tab:chain}
\begin{tabular}{@{}lrrrrr@{}}\toprule
Graph & $|\Omega|$ & Components & $h=10$ & $h=50$ & $h=100$\\\midrule
Triangle & 2 & 2 & 0.5 & 0.5 & 0.5 \\
Ring & 13 & 3 & 0.923 & 0.923 & 0.923 \\
Block & 6 & 2 & 0.631 & 0.5 & 0.5 \\
Dense & 44 & 1 & 0.321 & 0.00227 & $4.87\times10^{-6}$ \\
Irregular & 3 & 2 & 0.667 & 0.667 & 0.667 \\
 
\bottomrule\end{tabular}
\end{table}

Consider Ring and Dense in Table~\ref{tab:chain}.
Although both have five participants, on Ring two cyclic shifts are
isolated, giving TV distance $12/13$ however long we run the chain
from either shift. On Dense the switch graph is connected and even
the worst distance is below $10^{-5}$ after 100 steps. The across-run variation
for swaps combines dependence within paths with different initial states.
We infer no general mixing rate from these five examples.

\FloatBarrier
\subsection{Joint optimisation and sequential choices}\label{app:plans}

In comparing joint and sequential planning we count repeats in
realised schedules without imposing a marginal probability floor.
The joint procedure solves~\eqref{eq:mip}. The greedy procedure minimises
the number of previously used pairs in the current year, breaking ties
with independent uniform $[0,1)$ scores divided by $2n$. Their sum is
less than one, so they cannot overturn a one-repeat difference.

We used $n=6,12,24$, $T=2,4$ and eight seeds per
combination, restricting Bottleneck to $n=6$. Repeated runs on deterministic
graphs vary the greedy tie-breaking. We excluded No2 from sequential
comparisons since ordinary assignment does not enforce the cycle condition.

\begin{table}[!htbp]
\centering\small
\caption{Planning with soft repeats. Zero counts feasible cases with
optimum zero. Joint and greedy are sums of repeat counts on feasible cases.
Losses count cases where greedy used more repeats.}
\label{tab:plan}
\begin{tabular}{@{}lrrrrrr@{}}\toprule
Family & Total & Feasible & Zero & Joint & Greedy & Losses\\\midrule
Mixed & 48 & 48 & 40 & 48 & 48 & 0 \\
Iid50 & 48 & 39 & 25 & 48 & 52 & 4 \\
Changing & 48 & 41 & 38 & 20 & 21 & 1 \\
History1 & 48 & 48 & 40 & 96 & 96 & 0 \\
Bottleneck & 16 & 16 & 8 & 88 & 91 & 3 \\
No2 & 48 & 40 & 36 & 24 & -- & -- \\
 
\bottomrule\end{tabular}
\end{table}

The solver reported zero relative gap on all 232 feasible plans, each
checked directly for feasibility and repeat count. Of the 192 cases with
a comparator, greedy incurred extra repeats in eight, each by one
(Table~\ref{tab:plan}). Three came from the constructed graph. The small observed differences suggest a limited practical
advantage on these instances, although a poor first assignment can prevent
a repeat-free continuation.

For the 128 comparable cases with $n\le12$, a further sequential procedure
drew uniformly among assignments avoiding all previously used pairs.
If none existed it minimised the number of used pairs in that year by
linear assignment. Over ten runs per case it exceeded the joint optimum
in 105 of $1\,280$ runs. This procedure is uniform only among the current
repeat-free choices, and the ten runs per case share eligibility graphs. Even an exact uniform
choice this year can use pairs needed to complete next year's assignment,
as we saw when $\slotC$ was chosen in Example~\ref{ex:six}.
\FloatBarrier

\bibliographystyle{plainnat}
\bibliography{references}
\end{document}